\documentclass[preprint,10pt]{elsarticle}

\usepackage{amsthm,amsmath,amssymb}

\newtheorem{theorem}{Theorem}[section]
\newtheorem{lemma}{Lemma}\newtheorem{proposition}{Proposition}
\theoremstyle{definition}
\newtheorem{remark}{Remark}

\newcommand{\R}{\mathbb{R}}

\begin{document}
\begin{frontmatter}

\title{Blowing up ground state solutions for Cahn-Hilliard type equations}

\author[1]{Ioannis Arkoudis}
\ead{jarkoudis@impan.pl}

\author[2]{Panayotis Smyrnelis\corref{cor1}}
\ead{smpanos@math.uoa.gr}
\cortext[cor1]{Corresponding author}

\address[1]{Institute of Mathematics, Polish Academy of Sciences, ul. \'Sniadeckich 8, 00-656 Warsaw, Poland}
\address[2]{National and Kapodistrian University of Athens, Department of Mathematics, 15784 Athens, Greece}
\begin{abstract}
We consider the P.D.E. $\Delta u=W'(u)$, with a nonlinearity $W$ modeled after the Cahn-Hilliard potential, and construct higher dimensional ground state solutions, converging to a stable, blowing up, one dimensional profile $e_\lambda$. Our approach is based on a reduction to a ground state problem in a space of functions $\mathcal H$, where $e_\lambda$ is viewed as a local minimum of an effective potential $\mathcal W:\mathcal H\to(-\infty,\infty]$. 
\end{abstract}


\end{frontmatter}
\section{Introduction and main results}\label{sec1}
In this paper we consider the P.D.E.
\begin{equation}\label{pde}
\Delta u=W'(u), 
\end{equation}
with a nonlinearity modeled after the Cahn-Hilliard potential: 
\begin{equation}\label{ch}
W(u)=\frac{(u^2-1)^2}{4}+\delta u\Longrightarrow W'(u)=u^3-u+\delta \ (\text{with } 0<\delta<\frac{2}{3\sqrt{3}}).
\end{equation} 
It is an unbalanced potential, which has a negative global minimum at $z^-<-\frac{1}{\sqrt{3}}$, and a positive local minimum at $z^+>\frac{1}{\sqrt{3}}$. In addition, it is strictly convex on $(\frac{1}{\sqrt{3}},\infty)$, while it is decreasing on $(-\infty,z^-]$. The Cahn-Hilliard equation was largely studied in the literature. It is known (cf. for instance the classical works \cite{BGK,BerLionsI,brezis}, or for more recent developments \cite{alves,clap,med1,med2}) that it admits a \emph{ground state} solution $\bar v:\R^d\to\R$ (for every $d\geq 2$) converging asymptotically to the local minimum $z^+$. Denoting by
\begin{equation}\label{energy}
E_d(u)=\int_{\R^d}\big(\frac{1}{2}|\nabla u|^2+W(u)\big), \text{ or } E_d(u,\Omega)=\int_{\Omega}\big(\frac{1}{2}|\nabla u|^2+W(u)\big), \, \Omega\subset\R^d, 
\end{equation}
the energy functional associated to equation \eqref{pde}, this means that 
\begin{equation}\label{acv0}
\lim_{|(x_1,\ldots,x_d)|\to\infty}\bar v(x_1,\ldots,x_d)=z^+,  \  \bar v\not\equiv z^+,
\end{equation} 
and it holds  $E_d(\bar v) \leq E_d(u)$, for every nontrivial solution $u$ of \eqref{pde} in an appropriate class of functions converging asymptotically to $z^+$.\footnote{When $d=1$, there exists a unique even solution $u:\R\to \R$ of the Cahn-Hilliard O.D.E. $u''=W'(u)$, satisfying $\lim_{|x_1|\to\infty}u(x_1)=z^+$, and $u\not\equiv z^+$. It is called the \emph{homoclinic orbit}. For its existence and variational characterization, we refer to \cite[Theorem 5.4]{antonop}.}

Actually, the asymptotic convergence of ground state solutions is not limited to the standard case of some critical points of the potential $W$, such as $z^+$ in \eqref{acv0}. Given certain solutions $e:\R^k\supset \Omega\to\R$ of \eqref{pde} which are local but not global minima of $E_k$ (or a renormalized version of $E_k$), we developed in our recent work \cite{ark1} a method to construct ground state solutions  $\bar v:\R^{d}\times \Omega  \to \R$ (with $d \geq 2$) of \eqref{pde}, converging asymptotically to $e$. By defining a renormalized energy $\mathcal E$ related to functional $E$, this means that it holds 
\begin{subequations}\label{acv}
\begin{equation}
\lim_{|(x_1,\ldots,x_d)|\to\infty}\bar v(x_1,\ldots,x_d,x_{d+1},\ldots,x_{d+k} )=e(x_{d+1},\ldots,x_{d+k}), \ \forall (x_{d+1},\ldots,x_{d+k})\in \Omega, 
\end{equation} 
\begin{equation}
\bar v(x_1,\ldots,x_d,x_{d+1},\ldots,x_{d+k} )\not\equiv e(x_{d+1},\ldots,x_{d+k}),
\end{equation} 
\end{subequations}
and $\mathcal E(\bar v)\leq \mathcal E(u)$, for any other solution $u:\R^{d}\times \Omega  \to \R$ of \eqref{pde} in an appropriate class of functions satisfying \eqref{acv}. In this context, the ground state solution in \eqref{acv0} is derived by choosing for $e$, the constant solution $z^+$.

A first application of this method was given in \cite{ark1}, by considering a heteroclinic orbit $e$ of the O.D.E. system $e''=\nabla W(e)$. As a result, we obtained the homoclinic analogs of the heteroclinic double layers, initially constructed by Alama-Bronsard-Gui and Schatzman (cf. the original papers \cite{abg,scha} or \cite{alessio,ps2}, for the construction of such solutions, which are particularly relevant in the theory of phase transition systems). Our scope is to provide a second application for equation \eqref{pde}, with a class of potentials $W\in C^2(\R)$ satisfying the following set of assumptions:
\begin{subequations}\label{hhhh}
\begin{equation}\label{hh1}
\text{$W(0)=W'(0)=0$, $W'>0$ on $(0,\infty)$, and $W$ is convex on $(0,\infty)$,}
\end{equation}
\begin{equation}\label{hh2}
\text{$W(\zeta)<0$, for some $\zeta<0$,}
\end{equation}
\begin{equation}\label{hh3}
\text{$W$ is nonincreasing on $(-\infty,\zeta']$, for some $\zeta'\leq\zeta$,}
\end{equation}
\begin{equation}\label{growW}
\lim_{u\to+\infty}W'(u)=+\infty.
\end{equation}
\end{subequations}
Clearly, this class includes a translate of the Cahn-Hilliard potential in \eqref{ch}.

Given $\lambda>0$, we also consider the solutions $e_\lambda$ of the O.D.E. problem
\begin{equation}\label{ode}
e_\lambda''(s)=W'(e_\lambda(s)), \ e_\lambda(0)=\lambda, \ e_\lambda'(0)=0,
\end{equation}
which are even and defined on a maximal interval $(-l_\lambda,l_\lambda)$ (with $0<l_\lambda\leq +\infty$). One can see (cf. Proposition \ref{prop1}) that these orbits blow up as $|s|\to l_\lambda$, that is, $\lim_{|s|\to l_\lambda} e_\lambda(s)=+\infty$. We are interested in constructing ground state solutions $\bar v:\R^{d}\times (-l_\lambda,l_\lambda)\to\R$ (with $d \geq 2$) of \eqref{pde} corresponding to $e_\lambda$. Our approach is based on a reduction to a minimization problem in a Hilbert space of functions, following the standard technique of constrained minimization in \cite{BGK,BerLionsI,brezis}. As in these papers, the cases of dimensions $d \geq 3$ and $d=2$ differ and are treated separetely.

For this purpose, we consider the affine space of functions $e_\lambda+L^2(-l_\lambda,l_\lambda)$, where $ e_\lambda$ is identified with the origin, and define in the Hilbert space $\mathcal H:=L^2(-l_\lambda,l_\lambda)$ the effective potential  $\mathcal W: L^2(-l_\lambda,l_\lambda)\to(-\infty,+\infty]$ as follows:
\begin{equation}\label{defw}
\mathcal W(h)=\begin{cases}
\int_{-l_\lambda}^{l_\lambda}\big(\frac{1}{2}| h'|^2+[W(e_\lambda+h)-W(e_\lambda)-W'(e_\lambda) h]\big), \ \text{ when } h\in H^1_0(-l_\lambda,l_\lambda),\\
+\infty,  \text{ when } h\in L^2(-l_\lambda,l_\lambda)\setminus H^1_0(-l_\lambda,l_\lambda).\end{cases}
\end{equation}
Assuming \eqref{hhhh}, the potential $\mathcal W$ is well defined, and it is related to the energy functional $E_1$, since given a test function $\phi\in\mathcal D(-l_\lambda,l_\lambda)$, it holds $\mathcal W(\phi)=E_1(e_\lambda+\phi, \operatorname{supp} \phi)-E_1(e_\lambda,\operatorname{supp}\phi)$ (cf. Proposition 
\ref{prop2} (iv)). However, we point out that the energy of the solution $e_\lambda$ on the whole interval $(l_\lambda,l_\lambda)$ is infinite. This is the reason why $\mathcal W(h)$ cannot be defined for arbitrary $h\in H^1(-l_\lambda,l_\lambda)$, by the difference $E_1(e_\lambda+h, (-l_\lambda,l_\lambda))-E_1(e_\lambda,(-l_\lambda,l_\lambda))$.

Under assumptions \eqref{hhhh}, we  also prove in Proposition \ref{prop2} that for $0<\lambda\ll 1$ small enough, $\mathcal W$ satisfies the hypotheses of Theorem \ref{th1} below, applying to dimensions $d\geq 3$. The main point is that $e_\lambda$ is a local but not global minimum of $\mathcal W$.
  
\begin{theorem}\label{th1}\cite[Theorem 1]{ark1}
Let $\mathcal H$ be a separable Hilbert space. We denote by $\|\cdot\|_{\mathcal H}$ the norm in $\mathcal H$, and
consider a potential $\mathcal W$ satisfying the following assumptions:
\begin{itemize}
 \item[(\textbf{H1})] $\mathcal W:\mathcal H\to (-\infty,+\infty]$ is a sequentially weakly lower semicontinuous function such that $\inf_{\mathcal H}\mathcal W\in(-\infty,0)$.
 \item[(\textbf{H2})] $\mathcal W(0)=0$, and $\mathcal W(h)\geq 0$, if $\| h\|_{\mathcal H}\leq \delta$ (with $\delta>0$) i.e. $0$ is a local minimum of $\mathcal W$.   
 \item[(\textbf{H3})]  There exists $h_0$ such that $\sup_{t\in[0,1]} |\mathcal W(th_0)|<\infty$.
\end{itemize}
Next, given $d\geq 3$, we define the space of radial maps
$$\mathcal D^{1,2}_{rad}(\R^d;\mathcal H)=\{ \Xi \in  L^{2^*}(\R^d;\mathcal H): \nabla \Xi \in L^2(\R^d;\mathcal H^d), \Xi=\Xi\circ g, \forall g \in O(\R^d)\},$$
where $2^*:=\frac{2d}{d-2}$, as well as the class \footnote{We refer to \cite{kreuter} for the general theory of Sobolev spaces of vector valued functions, and to \cite[Chapter 1]{willem} for the definition and properties of $\mathcal D^{1,2}(\R^d)$)} 
\begin{equation}\label{class1}
\mathcal A=\left\lbrace \Xi\in\mathcal D^{1,2}_{rad}(\R^d;\mathcal H) ,   \ \mathcal W(\Xi)\in L^1(\R^d), \ \ \int_{\R^d}\mathcal W(\Xi)\leq -1 \right\rbrace.
\end{equation}
Then, the minimization problem
\begin{align}\label{minpb1}
T:=\min\left\lbrace \int_{\R^d}\dfrac{1}{2}\|\nabla \Xi(y)\|_{\mathcal H^d}^2\,  dy:\Xi \in\mathcal A \right\rbrace,
\end{align}
admits a solution $V\in\mathcal{A}$, such that  
\begin{itemize}
\item $\int_{\R^d}\dfrac{1}{2}\|\nabla V\|^2_{\mathcal{H}^d}=T$, $\int_{\R^d}\mathcal{W}(V)=-1$,
\item $ V \not \equiv 0$, \text{and } $\lim_{|y|\to\infty}\|V(y)\|_{\mathcal H}=0$ (cf.  \cite[inequality (17)]{ark1}).
\end{itemize}
\end{theorem}

In dimension $d=2$, in addition to \eqref{hhhh}, we suppose \emph{only} in the case where $l_\lambda=\infty$ or equivalently $\int_1^\infty \frac{du}{\sqrt{W(u)}}=\infty$ (cf. Proposition \ref{prop1}), that the potential $W$ satisfies
\begin{equation}\label{hh7}
\inf_{[\eta,\infty)}W''>0, \ \forall \eta>0.
\end{equation}
This extra hypothesis is necessary in dimension $d=2$, when $l_\lambda=\infty$,  to apply \cite[Theorem 2]{ark1}, which holds under the stronger assumption that $0$ is a \emph{nondegenerate} local minimum of $\mathcal W$ (cf. \eqref{h2strong} in Theorem \ref{th2} below, and property (v), in Proposition \ref{prop2}). 
\begin{theorem}\label{th2}\cite[Theorem 2]{ark1}
In addition to the hypotheses of Theorem \ref{th1}, we assume that 
\begin{equation}\label{h2strong}
\mathcal W(h)\geq \alpha\|h\|^2_{\mathcal H},
\end{equation}
for $\|h\|_{\mathcal H}\leq \delta'$, and for constants $\alpha,\delta'>0$. Next, we define in dimension $d=2$, the space of radial maps
$$ H^{1}_{rad}(\R^2;\mathcal H)=\{ \Xi \in H^{1}(\R^2;\mathcal H) : \Xi=\Xi\circ g, \forall g \in O(\R^2)\},$$
as well as the class
\begin{equation}\label{class2}
\mathcal A=\left\lbrace \Xi\in H^{1}_{rad}(\R^2;\mathcal H) :  \Xi\neq 0, \ \mathcal W(\Xi)\in L^1(\R^2), \ \ \int_{\R^2}\mathcal W(\Xi)\leq 0 \right\rbrace.
\end{equation}
Then, the minimization problem
\begin{equation}\label{minpb2}
T:=\min\left\lbrace \int_{\R^2}\frac{1}{2}\|\nabla \Xi(y)\|^2_{\mathcal H^2}\, dy : \Xi\in\mathcal A \right\rbrace,
\end{equation}
admits a solution $V\in\mathcal{A}$, such that  
\begin{itemize}
\item $\int_{\R^2}\dfrac{1}{2}\|\nabla V\|^2_{\mathcal{H}^2}=T$, $\int_{\R^2}\mathcal{W}(V)=0$,
\item $ V \not \equiv 0$, \text{and } $\lim_{|y|\to\infty}\|V(y)\|_{\mathcal H}=0$ (cf. \cite[Lemma 3]{ark1}).
\end{itemize}
\end{theorem}

\begin{remark}\label{decay}
Any map $\Xi$ belonging to  $\mathcal D^{1,2}_{rad}(\R^d;\mathcal H)$ when $d\geq 3$, or to  $H^{1}_{rad}(\R^2;\mathcal H)$, satisfies the asymptotic property $\lim_{|y|\to\infty}\|\Xi(y)\|_{\mathcal H}=0$ (cf. \cite[inequality (17) and Lemma 3]{ark1}).
\end{remark}
To recover from the minimizer $V$ provided by Theorems \ref{th1} and \ref{th2}, the ground state solutions $\bar v$ converging to $e_\lambda$, we proceed in several steps.
\begin{itemize}
\item[1)] In view of the monotonicity hypothesis \eqref{hh3} and the convexity of $W$ on $(0,+\infty)$, we first prove that $V$ can be chosen to be bounded, that is, for every $y\in\R^d$, the functions $V(y):(-l_\lambda,l_\lambda)\to\R$ satisfy the uniform bound $-\rho\leq V(y)\leq 0$, for a constant $\rho>0$ depending only on $W$ (cf. Lemma \ref{lem0}).
\item[2)] Next, we show in Lemmas \ref{lem1} and \ref{recover2}, that after rescaling the minimizer $V$, we obtain a map $V_0$ giving rise to a classical solution $\bar v(x_1,\ldots,x_{d+1}):=e_\lambda(x_{d+1})+[V_0(x_1,\ldots,x_d)](x_{d+1})$ of \eqref{pde}. 
\item[3)] In the sequel, given \emph{any} classical solution $u(x_1,\ldots,x_{d+1})\not\equiv e_\lambda(x_{d+1})$ of \eqref{pde} such that 
\begin{subequations}\label{propu}
\begin{equation}\label{propu1}
 u(x_1,\ldots,x_{d+1})=e_\lambda(x_{d+1})+[\Xi(x_1,\ldots,x_d)](x_{d+1}), 
\end{equation}
\begin{equation}\label{propu2}
 \text{ with }\Xi\in \mathcal D^{1,2}_{rad}(\R^d;\mathcal H)  \text{ when $d\geq 3$, or } \Xi\in H^1_{rad}(\R^2;\mathcal H), \text{ and } \mathcal W(\Xi)\in L^1(\R^d), 
\end{equation}
\end{subequations}
we show that the function $ \xi(x_1,\ldots,x_{d+1}):=[\Xi(x_1,\ldots,x_d)](x_{d+1})$ is negative and bounded. Moreover, $\xi(x_1,\ldots,x_{d+1})$ converges to $0$, as $|(x_1,\ldots,x_{d})|\to \infty$ or $|x_{d+1}|\to l_\lambda$. These results are derived from the maximum principle, and the functional properties of the class $\mathcal A$ (cf. Proposition \ref{AS}).
\item[4)] Finally, given a solution $u$ as in \eqref{propu}, we define  the renormalized energy functional:
\begin{align}\label{renormene1}
\mathcal E( u)=\int_{\R^d}\big(\frac{1}{2}\|\nabla \Xi(y)\|^2_{\mathcal H^d}+\mathcal W(\Xi(y))\big)dy.
\end{align} 
Notice that $\mathcal E$ decouples the partial derivatives $\frac{\partial u}{\partial x_1},\ldots,\frac{\partial  u}{\partial x_{d+1}} $, appearing in functional $E_{d+1}$, since setting $x=(x_1,\ldots,x_{d+1})$ and $y=(x_1,\ldots,x_d)$, it holds
$$\int_{\R^{d}}\|\nabla \Xi(y)\|^2_{\mathcal H^d}dy=\int_{\R^{d}\times(-l_\lambda,l_\lambda)}|\nabla_y u(x)|^2 dx,$$ while the contributions of the derivative $\frac{\partial u}{\partial x_{d+1}}$ and the potential $W(u)$ are incorporated in 
$\mathcal W(\Xi)$.
\item[5)] To conclude that $\bar v$ has the ground state property, we need \emph{only} in the case where $l_\lambda<\infty$ or equivalently $\int_1^\infty \frac{du}{\sqrt{W(u)}}<\infty$ (cf. Proposition \ref{prop1}) , the following growth conditions on $W$:
\begin{subequations}\label{growthw12}
\begin{equation}\label{growthw2}
\limsup_{u\to\infty}\frac{|W'''(u)|}{W''(u)}<\infty,
\end{equation} 
\begin{equation}\label{extrag}
 \text{and either } \lim_{u\to\infty}\frac{W(u)}{u^{2+\gamma}}=+\infty, \text{ or } \limsup_{u\to\infty}\frac{W''(u)}{u^{1-\gamma}}=0, \text{ for some } \gamma\in(0,1),
\end{equation} 
\end{subequations}
which presuppose that $W$ is $C^3$ smooth in a neighbourhood of $+\infty$, and $W''(u)>0$ for $u$ large enough. We also point out that integrations of \eqref{growthw2} give
\begin{equation}\label{growthw1}
\limsup_{u\to\infty} \frac{W''(u)}{ W'(u)}<\infty, \text{ and }\limsup_{u\to\infty} \frac{W'(u)}{ W(u)}<\infty.
\end{equation}
Assumptions \eqref{growthw12} are fullfilled for a large class of potentials with at most exponential growth (e.g. $W(u)\sim u^\beta$, $W(u)\sim  u^2(\ln u)^\beta$  or $W(u)\sim e^{\alpha u}$, with $\beta>2$, and $\alpha>0$). They are used to derive a Pohozaev identity for solutions $u$ as in \eqref{propu} (cf. Proposition \ref{AS2}), from which we deduce that 
$\mathcal E(\bar v)\leq \mathcal E( u)$, when  $u(x_1,\ldots,x_{d+1})\not\equiv e_\lambda(x_{d+1})$.
\end{itemize}
After these explanations, we can state our main result:
\begin{theorem}\label{thground}
Let $d\geq 2$, and $\lambda>0$. Let $W$ be a potential satisfying assumptions \eqref{hhhh}, and let $e_\lambda:(-l_\lambda,l_\lambda)\to\R$ be the solution of the O.D.E. problem \eqref{ode}. In dimension $d=2$, we assume further that  either $l_\lambda<\infty$, or $l_\lambda=\infty$ and \eqref{hh7} holds. Then, for every $0<\lambda\ll 1$ small enough, there exists a solution $\bar v\in C^2(\R^d\times(-l_\lambda,l_\lambda))$ of \eqref{pde} with the following properties:
\begin{itemize}
\item[(i)] $\bar v<0$ and  $\bar v(y,x_{d+1})=\bar v(z,x_{d+1})$, whenever $|y|=|z|$ (with $y,z\in \R^d$),
\item[(ii)] $\lim_{|x_{d+1}|\to l_\lambda}(\bar v (y,x_{d+1})-e_\lambda(x_{d+1}))=0$, uniformly in $y=(x_1,\ldots,x_{d})\in\R^d$,
\item[(iii)] $\lim_{|y|\to\infty}(\bar v (y,x_{d+1})-e_\lambda(x_{d+1}))=0$, uniformly in $x_{d+1}\in(-l_\lambda,l_\lambda)$.
\end{itemize}
Moreover, when either $l_\lambda=\infty$, or $l_\lambda<\infty$ and \eqref{growthw12} holds, $\bar v$ has the ground state property: 
\begin{itemize}
\item[(iv)] given any solution $u\in C^2(\R^d\times(-l_\lambda,l_\lambda))$ of \eqref{pde}, satisfying \eqref{propu} and $u(x_1,\ldots,x_{d+1})\not\equiv e_\lambda(x_{d+1})$, we have $\mathcal E(\bar v)\leq\mathcal E(u)$, where $\mathcal E$ is the renormalized energy functional defined in \eqref{renormene1}. 
\end{itemize}
\end{theorem}
\begin{remark}
Theorem \ref{thground} holds for all values of $\lambda>0$, for which $\inf_{\mathcal H}\mathcal W<0$, since then, the assumptions of Theorems \ref{th1} and \ref{th2} are fullfilled.  
\end{remark}

Theorem \ref{thground} as well as our previous results in \cite[Theorems 4 and 9]{ark1} outline the hierarchical structure of solutions of \eqref{pde}, since the higher dimensional solutions constructed therein reproduce the structure of lower dimensional solutions in an appropriate space of functions $\mathcal H$. Indeed, there is a perfect analogy between the Cahn-Hilliard potential $W$ defined in $\R$, and the effective potential $\mathcal W$ defined in $\mathcal H$. On the one hand, the local minimum $z^+$ of $W$ has its counterpart in the orbit $e_\lambda$, which is a local  minimum of $\mathcal W$. On the other hand, the $d$-dimensional ground state solution converging to $z^+$ in \eqref{acv0}, has its counterpart in the  the $d+1$-dimensional solution provided by Theorems \ref{thground}. This analogy is also clear, if we compare the expressions of $E$ and $\mathcal E$, as well as the corresponding Pohozaev identities.

The plan of the remaining sections is as follows. In Section \ref{sec:2} we gather some results for the orbit $e_\lambda$ and the effective potential $\mathcal W$. In Section \ref{sec:3} we give the proof of Theorem \ref{thground}, while in Section \ref{sec:4} we establish a Pohozaev identity for cylindrically symmetric solutions.

Throughout the paper, we denote a point of $\R^d\times(-l_\lambda,l_\lambda)$, by $x=(x_1,\ldots,x_{d+1})$ or $x=(y,x_{d+1})$, with $y\in \R^d$.

\section{Properties of $e_\lambda$ and $\mathcal W$}\label{sec:2}
We shall first establish several properties of the one dimensional solutions $e_\lambda$.
\begin{proposition}\label{prop1}  
Assuming \eqref{hh1} and \eqref{growW}, the solution $e_\lambda$ of problem \eqref{ode} is even, and defined on the maximal interval $(-l_\lambda,l_\lambda)$, with
\begin{equation*}
l_\lambda=\int_0^\infty\frac{dt}{\sqrt{2(W(t+\lambda)-W(\lambda))}}\in(0, +\infty],
\end{equation*}
and
\begin{subequations}\label{grow3}
\begin{equation}\label{grow1}
\int_1^\infty\frac{dt}{\sqrt{W(t)}}<\infty \Longrightarrow l_\lambda<\infty, \ \forall \lambda>0,  
\end{equation}
\begin{equation}\label{grow2}
\int_1^\infty\frac{dt}{\sqrt{W(t)}}=\infty \Longrightarrow l_\lambda=\infty, \ \forall \lambda>0.
\end{equation}
\end{subequations}
Moreover, $e_\lambda:[0,l_\lambda)\to[\lambda,+\infty)$ is strictly increasing and onto, while the function $(0,\infty)\ni \lambda\mapsto l_\lambda\in (0,\infty)$ is continuous, strictly decreasing, and onto, provided that \eqref{grow1} holds. Finally, if $0<\lambda<\mu$, we have $e_\lambda<e_\mu$ on $(-l_\mu,l_\mu)$, and as $\lambda\to 0$, $e_\lambda$ converges uniformly to $0$ on bounded intervals.
\end{proposition}
\begin{proof}
The solution $e_\lambda$ is even, since the function $s \mapsto e_\lambda(-s)$ also solves \eqref{ode}. Let $(-l_\lambda,l_\lambda)$ be its maximal interval of existence. In view of the conservation of the total mechanical energy, we have $\frac{|e_\lambda'(s)|^2}{2}=W(e_\lambda(s))-W(\lambda)\geq 0$, $\forall s\in (-l_\lambda,l_\lambda)$, thus $e_\lambda\geq\lambda$, and $e_\lambda$ is stricly convex on $(-l_\lambda,l_\lambda)$. In particular, $e_\lambda$ is increasing on $[0,l_\lambda)$, with $e_\lambda([0,l_\lambda))=[\lambda,\infty)$. Let  $\phi_\lambda=e_\lambda^{-1}:[\lambda,\infty)\to[0,l_\lambda)$, be its inverse function, which satisfies $\phi_\lambda'(t)=\frac{1}{\sqrt{2(W(t)-W(\lambda))}}$, $\forall t\in (\lambda,\infty)$, since it holds $e_\lambda'(s)=\sqrt{2(W(e_\lambda(s))-W(\lambda))}>0$, $\forall s\in (0,l_\lambda)$. To determine $l_\lambda\in(0, +\infty]$, we compute the integral: 
$$l_\lambda=\int_{\lambda}^{\infty}\phi_\lambda'(t)dt=\int_0^\infty\frac{dt}{\sqrt{2(W(t+\lambda)-W(\lambda))}}.$$
From this expression of $l_\lambda$, \eqref{grow3} is straightforward.
On the other hand, since $W$ is convex on $(0,\infty)$, one can see that $0<\lambda<\mu$ implies that 
\begin{equation}
\label{notall}
\frac{1}{\sqrt{2(W(t+\mu)-W(\mu))}}\leq \frac{1}{\sqrt{2(W(t+\lambda)-W(\lambda))}}, \ \forall t\in [0,\infty),
\end{equation}
and in view of our assumption that $\lim_{u\to+\infty}W'(u)=+\infty $ (cf. \eqref{growW}), the equality in \eqref{notall} cannot hold for every $t \geq 0$. Consequently, assuming \eqref{grow1}, we have the following results: 
\begin{itemize}
\item The function  $\lambda\mapsto l_\lambda$ is decreasing on $(0,\infty)$. Its continuity follows by dominated convergence, using the bound in \eqref{notall}. \item Similarly, by dominated convergence we get $\lim_{\lambda\to\infty}l_\lambda=0$, since in view of \eqref{growW}, we have $$\lim_{\lambda \to \infty}\frac{1}{\sqrt{2(W(t+\lambda)-W(\lambda))}}=0, \ \forall t>0.$$ 
\item Finally, we obtain by monotone convergence: $$\lim_{\lambda\to 0}l_\lambda=\lim_{\lambda \to 0}\int_0^\infty\frac{dt}{\sqrt{2(W(t+\lambda)-W(\lambda))}}=\int_0^\infty\frac{dt}{\sqrt{2W(t)}}=\infty.$$   
\end{itemize}
To prove that given $0<\lambda<\mu$, it holds $e_\lambda<e_\mu$ on $(-l_\mu,l_\mu)$, we assume by contradiction that $e_\lambda$ and $e_\mu$ intersect at $m<l_\mu$, for the first positive time. That is, we have $e_\lambda<e_\mu$ on $(-m,m)$, and $e_\lambda(m)=e_\mu(m)$. Then, the convexity of $W$ implies that $(e_\mu-e_\lambda)''=W'(e_\mu)-W'(e_\lambda)\geq 0$ on $(-m,m)$. Thus, we get $e_\lambda\equiv e_\mu$ on $[-m,m]$, which is impossible. To deduce that as $\lambda\to 0$, $e_\lambda$ converges uniformly to $0$ on bounded intervals $[-m,m]$, it suffices to check that $\lim_{\lambda \to 0}e_\lambda(m)=0$. This follows from the fact that
$$m=\int_0^{e_\lambda(m)-\lambda}\frac{dt}{\sqrt{2(W(t+\lambda)-W(\lambda))}},$$ $$\text{ and }\lim_{\lambda \to 0} \int_0^{\epsilon}\frac{dt}{\sqrt{2(W(t+\lambda)-W(\lambda))}}=\int_0^{\epsilon}\frac{dt}{\sqrt{2(W(t))}}=\infty,  \  \forall\epsilon>0 .$$
Indeed, if $\lim_{\lambda\to 0}e_\lambda(m)=\epsilon>0$, we reach a contradiction.
\end{proof}

Next, we check that the effective potential $\mathcal W$ is well defined, and satisfies for $0<\lambda\ll 1$ small enough the assumptions of Theorems \ref{th1} and \ref{th2}.

\begin{proposition}\label{prop2}  
Assuming \eqref{hhhh}, the potential $\mathcal W$ is well defined, and satisfies the following properties:
\begin{itemize}
 \item[(i)] $\inf_{\mathcal H}\mathcal W>-\infty$, and the function $\mathcal W:\mathcal H\to (-\infty,+\infty]$ is sequentially weakly lower semicontinuous.
 \item[(ii)]  $\mathcal W(h)\geq 0$ holds for $\| h\|_{L^2}\leq \delta$, and for a constant $\delta>0$.
 \item[(iii)] $\mathcal W(0)=0$, and for $0<\lambda\ll 1$ small enough, there exists $h_\lambda\in H^1_0(-l_\lambda,l_\lambda)$ such that $\mathcal W(h_\lambda)<0$, and $\sup_{t\in[0,1]} |\mathcal W(th_\lambda)|<\infty$. 
 \item[(iv)] Given a test function $\phi\in\mathcal D(-l_\lambda,l_\lambda)$, it holds $\mathcal W(\phi)=E_1(e_\lambda+\phi, \operatorname{supp} \phi)-E_1(e_\lambda,\operatorname{supp}\phi)$.
\end{itemize}
Assuming further that either $l_\lambda<\infty$ or $l_\lambda=\infty$ and \eqref{hh7} holds, then $\mathcal W$ has a nondegenerate local minimum at $0$: 
\begin{itemize}
 \item[(v)]  $\mathcal W(h)\geq \alpha\|h\|^2_{\mathcal H}$ holds for $\|h\|_{L^2}\leq \delta'$, and for constants $\alpha,\delta'>0$.  
\end{itemize}

\end{proposition}
\begin{proof}
(i) Let  
\begin{equation}\label{deff}
f(s,h):=W(e_\lambda(s)+h)-W(e_\lambda(s))-W'(e_\lambda(s)) h, \ \forall (s,h)\in(-l_\lambda,l_\lambda)\times\R,
\end{equation}
 and let $\mu:=\min_{(-\infty,0]}W<0$.  Setting $M:=\frac{\mu}{W'(\lambda)}$, we have $W(u)\geq \mu \geq W'(\lambda)u$, $\forall u<M$. Thus, it holds $f(s,h)\geq 0$, for $s\in(-l_\lambda,l_\lambda)$ and $h\in(-\infty,-e_\lambda(s)+M)$. On the other hand, in view of the convexity of $W$ on $(0,\infty)$, it is clear that  $f(s,h)\geq 0$, for $(s,h)\in(-l_\lambda,l_\lambda)\times(-e_\lambda(s),\infty)$. Next, using the fact that  $\lim_{u\to+\infty}W'(u)=+\infty$  (cf. \eqref{growW}) as well as the convexity of $W$ on $(0,\infty)$, we obtain by monotone convergence that $$\lim_{u \to \infty}(W(u)-W'(u)u)= -\lim_{u \to \infty}\int_0^u(W'(u)-W'(t))dt=-\infty.$$
Consequently, since $\lim_{|s|\to l_\lambda }e_\lambda(s)=+\infty$, there exists a constant $\sigma\in(0,l_\lambda)$, such that
$\mu\geq W(e_\lambda(s))-W'(e_\lambda(s)) e_\lambda(s)$, for $|s|\in(\sigma,l_\lambda)$. By definition of $\mu$, this implies that   $f(s,h)\geq 0$, for $|s|\in(\sigma,l_\lambda)$ and $h\in(-\infty,-e_\lambda(s)]$. Gathering the previous results, we deduce that $f(s,h)$ may be negative only on the set $\{(s,h): s\in[-\sigma,\sigma], h\in[-e_\lambda(s)+M, -e_\lambda(s)]\}\subset K:=[-\sigma,\sigma]\times[-e_\lambda(\sigma)+M, -\lambda]$. In particular, it also holds
\begin{equation}\label{ccc}
f(s,h)\geq -ch^2, \  \forall (s,h)\in(-l_\lambda,l_\lambda)\times\R, \text{ with } c:=\frac{\min_K f}{\lambda^2}. 
\end{equation}
This proves that  
\begin{subequations}\label{w33}
\begin{equation}\label{ww1}
2\sigma\min_K f\leq \int_{-l_\lambda}^{l_\lambda}f(e_\lambda(s),h(s))ds\leq\mathcal W(h)\leq +\infty, \ \forall h\in L^2(-l_\lambda,l_\lambda),  
\end{equation}
\begin{equation}\label{ww2}
\frac{1}{2}\|h'\|_{L^2}^2-c\|h\|_{L^2}^2\leq\mathcal W(h), \ \forall h\in H^1(-l_\lambda,l_\lambda),
\end{equation}
\end{subequations}
and $\mathcal W$ is well defined.

To prove that $\mathcal W$ is sequentially weakly lower semicontinuous, we consider a sequence $\{h_k\}\subset L^2(-l_\lambda,l_\lambda)$ so that $h_k \rightharpoonup h$ in $L^2$, and in particular $\{h_k\}$ is bounded in $L^2$. Clearly, we may assume that $l:=\liminf_{k\to \infty}\mathcal W(u_k)<\infty$ (since otherwise the statement is trivial), and up to subsequence we have $\lim_{k\to \infty}\mathcal W(h_k)=l$. Next, in view of \eqref{ww2}, we obtain that $\{h'_k\}$ is bounded in $L^2$. Consequently, $\{h_k\}$ is also bounded in $H^1_0$. Thus, $\{h_k\}$ is equibounded and equicontinuous, and the theorem of Ascoli implies that (up to subsequence) $h_k$ converges as $k\to\infty$, to a function $\tilde h$ in $C_{loc}(\R)$, if $l_\lambda=\infty$, or in $C([-l_\lambda,l_\lambda])$, if $l_\lambda<\infty$.
On the other hand, we have that $h'_k \rightharpoonup k$, in $L^2$ (up to subsequence). In addition, one can easily see that  $h=\tilde h\in H^1_0$, and $h'=k$. Finally, by the weakly semicontinuity of the $L^2$ norm and Fatou's Lemma, we deduce that 
\begin{subequations}
\begin{equation*}
\|h'\|^2_{L^2}\leq\liminf_{k\to\infty}\|h'_k\|^2_{L^2},  
\end{equation*}
\begin{equation*}
\int_{[-\sigma,\sigma]} f(s, h(s))ds\leq\liminf_{k\to\infty}\int_{[-\sigma,\sigma]} f(s, h_k(s))ds \   \text{  (since $f$ is bounded from below)},
\end{equation*}
\begin{equation*}
\int_{(-l_\lambda,l_\lambda)\setminus [-\sigma,\sigma]} f(s, h(s))ds\leq\liminf_{k\to\infty}\int_{(-l_\lambda,l_\lambda)\setminus [-\sigma,\sigma]} f(s, h_k(s))ds \ \text{ (since $f(s,h)\geq 0$, when $s\notin [-\sigma,\sigma]$)},
\end{equation*}
\end{subequations}
that is $\mathcal W(h)\leq l=\liminf_{k\to \infty}\mathcal W(h_k)$.

(ii)--(v) Let $\epsilon>0$ be such that   
\begin{equation}\label{epsi}
\forall h\in H^1(-l_\lambda,l_\lambda): \ \ \|h\|_{H^1}^2= \|h'\|_{L^2}^2+\|h\|_{L^2}^2 \leq \epsilon\Longrightarrow \|h\|_{L^\infty}\leq \frac{\lambda}{2}.
\end{equation}
If $\|h\|_{H^1}^2\leq \epsilon$, it is clear in view of the convexity of $W$, that $f(s,h(s))\geq 0$, $\forall s\in (-l_\lambda,l_\lambda)$. Thus, we have $\mathcal W(h)\geq 0$. Next, we take $h\in L^2(-l_\lambda,l_\lambda)$, with $\|h\|_{L^2}\leq \delta:=\sqrt{\frac{\epsilon}{2c+1}}$, and distinguish two cases. If $\|h'\|_{L^2}^2\geq 2c\|h\|_{L^2}^2$, it follows from \eqref{ww2} that $\mathcal W(h)\geq 0$. Otherwise, if  $\|h'\|_{L^2}^2\leq 2c\|h\|_{L^2}^2$, we get $\|h\|_{H^1}^2 \leq \epsilon$, and according to what precedes we still have $\mathcal W(h)\geq 0$. This proves (ii).

To establish (v), we now take $\delta':=\sqrt{\frac{\epsilon}{2c+2}}$, and consider again $h\in L^2(-l_\lambda,l_\lambda)$, with $\|h\|_{L^2}\leq \delta'$. 

When $l_\lambda=\infty$, we have by assumption \eqref{hh7}, $\beta:=\inf_{[\frac{\lambda}{2},\infty)}W''>0$. As previously, we distinguish two cases. If $\|h'\|_{L^2}^2\geq (2c+1)\|h\|_{L^2}^2$, it follows from \eqref{ww2} that $\mathcal W(h)\geq\frac{1}{2} \|h\|_{L^2}^2$. Otherwise, if  $\|h'\|_{L^2}^2\leq (2c+1)\|h\|_{L^2}^2$, we get $\|h\|_{H^1}^2 \leq \epsilon$, and $\|h\|_{L^\infty}\leq \frac{\lambda}{2}$. Consequently, it holds $f(s,h(s))\geq \frac{\beta}{2}h^2$, $\forall s\in \R$, and $\mathcal W(h)\geq  \frac{\beta}{2}\|h\|^2_{L^2}$. In both situations, we have  $\mathcal W(h)\geq \alpha \|h\|^2_{L^2}$, with $\alpha:=\frac{1}{2}\min (\beta,1)$.

On the other hand, when $l_\lambda<\infty$, the Poincar\'e inequality implies that 
\begin{equation}\label{poin}
\forall h\in H^1_0(-l_\lambda,l_\lambda): \ \ \|h\|_{H^1}^2 \leq \epsilon\Longrightarrow \mathcal W(h)\geq \frac{1}{2}\|h'\|_{L^2}^2\geq \bar\beta \|h\|_{L^2}^2,
\end{equation}
for some constant $\bar \beta>0$. Clearly, \eqref{poin} also holds for every $h\in H^1(-l_\lambda,l_\lambda)$, such that $\|h\|_{H^1}^2 \leq \epsilon$, since $\mathcal W(h)=+\infty$, if  $h\notin H^1_0(-l_\lambda,l_\lambda)$. As previously, when $\|h'\|_{L^2}^2\geq (2c+1)\|h\|_{L^2}^2$, we get $\mathcal W(h)\geq\frac{1}{2} \|h\|_{L^2}^2$. Otherwise, when  $\|h'\|_{L^2}^2\leq (2c+1)\|h\|_{L^2}^2$, we have $\|h\|_{H^1}^2 \leq \epsilon$, and in view of \eqref{poin}, $\mathcal W(h)\geq  \bar \beta\|h\|^2_{L^2}$. In both cases, we obtain  $\mathcal W(h)\geq \alpha \|h\|^2_{L^2}$, with $\alpha:=\min (\bar \beta,\frac{1}{2})$.

(iii) It is obvious that $\mathcal W(0)=0$. Next, we choose a constant $m>1$ large enough, satisfying the inequality $|\zeta|^2+2(m-1)W(\zeta)+2\int_{-1}^0 W (-\zeta u) du <0$. We can also find a constant $\lambda_m>0$, such that there holds $l_\lambda>m$, provided that $\lambda\in (0,\lambda_m)$. For such values of $\lambda$, we define 
\begin{equation}\label{defhh}
h_\lambda(s):=\begin{cases}
-e_\lambda(m)+\zeta  &\text{ when } |s|\leq m-1,\\
(e_\lambda(m)-\zeta)(|s|-m) &\text{ when } m-1\leq |s|\leq m,\\
0 &\text{ when } |s|\geq m.
\end{cases}
\end{equation}
As $\lambda\to 0$, the functions $h_\lambda$ are unifomly bounded, and we have $\lim_{\lambda\to 0}e_\lambda(s)=0$ uniformly on $[-m,m]$. Thus, one can check that 
\begin{align*}
\mathcal W(h_\lambda)&=|e_\lambda(m)-\zeta|^2+2\int_{0}^{m}[W(e_\lambda+h_\lambda)-W(e_\lambda)-W'(e_\lambda) h_\lambda],\\
\lim_{\lambda\to 0}\mathcal W(h_\lambda)&=|\zeta|^2+2(m-1)W(\zeta)+2\int_{m-1}^m W (-\zeta(s-m)) ds<0.\\
\end{align*}
This proves that $\mathcal W(h_\lambda)<0$, for $0<\lambda\ll 1$ small enough. On the other hand, since $\operatorname{supp} h_\lambda\subset[-m,m]$, and $\max_{[-m,m]}|h_\lambda|=e_\lambda(m)+|\zeta|$, we have 
$$|f(s,th_\lambda(s))|\leq\tilde\mu |h_\lambda(s)|^2, \ \forall s\in   (-l_\lambda,l_\lambda), \ \forall t \in[0,1] ,$$
where $\tilde\mu:=\max\{W''(u): |u|\leq 2e_\lambda(m)+|\zeta|\}$. From this bound it is straightforward that $\sup_{t\in[0,1]} |\mathcal W(th_\lambda)|\leq \|h'_\lambda\|_{L^2}^2+\tilde \mu\|h_\lambda\|^2_{L^2}<\infty$.

(iv)  Given a test function $\phi\in\mathcal D(-l_\lambda,l_\lambda)$, we have
\begin{align*}\label{signhh}
\mathcal W(\phi)&=\int_{-l_\lambda}^{l_\lambda}\big(\frac{1}{2}| \phi'|^2+[W(e_\lambda+\phi)-W(e_\lambda)-W'(e_\lambda) \phi]\big)=\int_{-l_\lambda}^{l_\lambda}\big(\frac{1}{2}| \phi'|^2+[W(e_\lambda+\phi)-W(e_\lambda)-e''_\lambda \phi]\big)\\
&=\int_{-l_\lambda}^{l_\lambda}\big(\frac{1}{2}| \phi'|^2+e'_\lambda \phi'+W(e_\lambda+\phi)-W(e_\lambda)\big)=\int_{-l_\lambda}^{l_\lambda}\big(\frac{1}{2}|e'_\lambda+ \phi'|^2+W(e_\lambda+\phi)-\frac{1}{2}|e'_\lambda|^2-W(e_\lambda)\big)\\
&=E_1(e_\lambda+\phi, \operatorname{supp} \phi)-E_1(e_\lambda,\operatorname{supp}\phi).
\end{align*}
\end{proof}

\section{Proof of Theorem \ref{thground}}\label{sec:3}
The proof of Theorem \ref{thground} is divided in several steps.

\underline
{Step 1}: We show in Lemma \ref{lem0} below, that the minimizer $V$ provided by Theorems \ref{th1} and \ref{th2} can be chosen to be bounded.
\begin{lemma}\label{lem0}  
There exists a minimizer $V$ of problem \eqref{minpb1} (respectively \eqref{minpb2}), such that for every $y\in\R^d$, the functions $V(y):(-l_\lambda,l_\lambda)\to\R$ satisfy the bound $-\rho\leq V(y)\leq 0$, for a constant $\rho>0$ depending only on $W$. 
\end{lemma}
\begin{proof}
We shall first establish some further properties of the function $f(s,h)$ defined in \eqref{deff}. On the one hand, in view of the convexity of $W$ on $(0,\infty)$, it is obvious that 
\begin{equation}\label{bound0}
f(s,h)\geq f(s,0)=0, \  \forall (s,h)\in(-l_\lambda,l_\lambda)\times[0,\infty).
\end{equation}
On the other hand, setting $w_0:=\max_{[\zeta',0]}|W'|$, and choosing $u_0>0$ such that $W'(u_0)\geq w_0$ (cf. \eqref{growW}), our claim is that
\begin{equation}\label{boundr}
f(s,h)\geq f(s,-\rho), \  \forall (s,h)\in(-l_\lambda,l_\lambda)\times(-\infty,-\rho],  \text{ with $\rho:=u_0-\zeta'$}. 
\end{equation}
Indeed, assuming that $h\leq-\rho$, we distinguish the following cases. 

(Case 1) If $e_\lambda(s)-\rho\leq\zeta'$ holds (which is true when $e_\lambda(s)\leq u_0$), we have in view of \eqref{hh3}: 
$$f(s,h)-f(s,-\rho)=(W(e_\lambda(s)+h)-W(e_\lambda(s)-\rho))-W'(e_\lambda(s)) (h+\rho)\geq 0.$$

(Case 2) Otherwise, if $e_\lambda(s)+h\leq\zeta'\leq e_\lambda(s)-\rho$ and $e_\lambda(s)\geq u_0$, we write
\begin{align*}
f(s,h)-f(s,-\rho)&=(W(e_\lambda(s)+h)-W(\zeta'))+W(\zeta')-W(e_\lambda(s)-\rho)-W'(e_\lambda(s)) (h+\rho).
\end{align*}
Next, we notice that $|W(\zeta')-W(e_\lambda(s)-\rho)|\leq W'(e_\lambda(s)) (e_\lambda(s)-\rho-\zeta')\leq - W'(e_\lambda(s)) (h+\rho)$, since we have
\begin{equation}\label{maxu}
\max_{[\zeta',e_\lambda(s)]}|W'|=W'(e_\lambda(s)), \text{ for $e_\lambda(s)\geq u_0$}.
\end{equation}
Using again \eqref{hh3}, we deduce that $f(s,h)-f(s,-\rho)\geq 0$. 

(Case 3) Finally, if $\zeta'\leq e_\lambda(s)+h$ and $e_\lambda(s)\geq u_0$, we still have in view of \eqref{maxu}:
\begin{align*}
f(s,h)-f(s,-\rho)&=W(e_\lambda(s)+h)-W(e_\lambda(s)-\rho)-W'(e_\lambda(s)) (h+\rho)\geq 0.
\end{align*}
This completes the proof of \eqref{boundr}. 

Next, we consider the projection $P:\R\to[-\rho,0]$ onto the closed interval $[-\rho,0]$. That is, we have for 
$h\in \mathcal H= L^2(-l_\lambda,l_\lambda)$:
\begin{equation*}
Ph(s):=\begin{cases}
0  &\text{ when }  h(s)\geq 0,\\
h(s)  &\text{ when } -\rho\leq h(s)\leq 0,\\
-\rho  &\text{ when } h(s)\leq -\rho,
\end{cases}
\end{equation*}
and in view of \eqref{bound0} and \eqref{boundr}, one can see that $\mathcal W(Ph)\leq \mathcal W(h)$. Given a minimizer $V$ of problem \eqref{minpb1} (respectively \eqref{minpb2}), we shall prove that the map $PV: \R^d\ni y\mapsto P(V(y))\in \mathcal H$ (which clearly satisfies the desired bound) also solves the minimization problem \eqref{minpb1} (respectively \eqref{minpb2}).  Indeed, given $h_1,h_2\in \mathcal H $, it holds $\|Ph_1-Ph_2\|_{\mathcal H}\leq \|h_1-h_2\|_{\mathcal H}$. Consequently, the map $PV$ belongs to $\mathcal D^{1,2}_{rad}(\R^d;\mathcal H)$ or $H^{1}_{rad}(\R^2;\mathcal H)$ respectively, and it satisfies $\|\nabla(PV)(y)\|_{\mathcal H^d}\leq \|\nabla V(y)\|_{\mathcal H^d}$  for a.e. $y\in \R^d$ (cf. \cite[Corollary 4.14]{kreuter}). 
On the other hand, since it holds $\mathcal W((PV)(y))\leq \mathcal W(V(y))$ for every $y\in\R^d$, one can check using (i) and (ii) in Proposition \ref{prop2}, as well as the limit  $\lim_{|y|\to\infty}\|PV(y)\|_{\mathcal H}=0$, that  $\mathcal W(PV)\in L^1(\R^d)$. It is also obvious that $\int_{\R^d}\mathcal W(PV)\leq -1$ when $d\geq 3$, while  $\int_{\R^2}\mathcal W(PV)\leq 0$, when $d=2$. Finally, it remains to show that $PV\not\equiv 0$,   when $d=2$. Otherwise, if $PV\equiv 0$, the functions $V(y)$ are nonnegative for almost every $y\in\R^d$, and in view of the convexity of $W$ on $(0,\infty)$, we have $\mathcal W(V(y))\geq 0$ almost everywhere.  Using also the continuity of the map $(0,\infty)\ni r\mapsto V(r)\in\mathcal H$, viewed as a function of $r=|y|$, as well as the limit $\lim_{|y|\to\infty}\|V(y)\|_{\mathcal H}=0$ and the fact that $V\not\equiv 0$, we deduce that it holds $0<\|V(y)\|_{\mathcal H}\leq\delta'$, for $r_1\leq |y|\leq r_2$, and constants $0<r_1<r_2$. Consequently, Proposition \ref{prop2} (v) implies that
$$\int_{\R^2}\mathcal{W}(V)\geq \int_{r_1\leq|y|\leq r_2}\mathcal{W}(V(y))dy\geq\alpha \int_{r_1\leq|y|\leq r_2}\|V(y)\|_{\mathcal H}^2>0,$$
a contradiction. This proves that $PV\not\equiv 0$.
\end{proof}

\underline
{Step 2}: In the next Lemma, we establish that to any map $\Xi\in \mathcal D^{1,2}_{rad}(\R^d;\mathcal H)$ when $d\geq 3$ (respectively $\Xi\in H^1_{rad}(\R^2;\mathcal H)$ when $d=2$), such that $\mathcal W(\Xi)\in L^1(\R^d)$, corresponds a Sobolev function $\xi: \R^d\times(-l_\lambda,l_\lambda)\to\R$.

\begin{lemma}\label{lem1}  
(i) Let $d\geq 2$, and let $\Xi$ be a map of $\mathcal D^{1,2}_{rad}(\R^d;\mathcal H)$ when $d\geq 3$ (respectively  $H^{1}_{rad}(\R^2;\mathcal H)$ when $d=2$), such that $\mathcal W(\Xi)\in L^1(\R^d)$. We set $\xi(x):=[\Xi(y)](x_{d+1})$, with $x=(x_1, \ldots,x_d,x_{d+1})\in\R^d\times(-l_\lambda,l_\lambda) $, $y=(x_1, \ldots,x_d)\in\R^d$, and $x_{d+1}\in(-l_\lambda,l_\lambda)$. Then, we have $\xi\in H^1(B_d(0,R)\times(-l_\lambda,l_\lambda) )$, for every open ball $B_d(0,R)$ of $\R^d$, centered at $0$, and in particular $\xi\in H^1(\R^2\times(-l_\lambda,l_\lambda) )$, when $d=2$.

(ii) On the other hand, given $R>0$ and $0<L<l_\lambda$, we define the subspace $H^1_{0,rad}(B_d(0,R)\times (-L,L))$ of functions $\phi \in  H^1_0(B_d(0,R)\times(-L,L) )$, which are radial with respect to $y$, i.e. $\phi( gy,x_{d+1})=\phi(y,x_{d+1})$, $\forall g \in O(\R^d)$, and for a.e. $(y,x_{d+1})\in B_d(0,R)\times(-L,L) $. Any $\phi\in  H^1_{0,rad}(B_d(0,R)\times (-L,L))$, is extended to a map of $H^1(\R^{d}\times(-l_\lambda,l_\lambda))$ by setting $\phi\equiv 0$ on $\R^{d}\times(-l_\lambda,l_\lambda)\setminus B_d(0,R)\times(-L,L)$. Then, setting $[\Phi(y)](x_{d+1}):=\phi(x)$, we have $\Xi+\Phi\in\mathcal D^{1,2}_{rad}(\R^d;\mathcal H)$ when $d\geq 3$ (respectively  $\Xi+\Phi\in H^{1}_{rad}(\R^2;\mathcal H)$ when $d=2$), and $\mathcal W(\Xi+\Phi)\in L^1(\R^d)$, if we assume further that $\xi, \, \phi\in  L^\infty(\R^d\times (-l_\lambda,l_\lambda))$.
\end{lemma}

\begin{proof}
(i) We only examine the case of dimensions $d\geq 3$, since the proof is similar in dimension $2$. Given $d\geq 3$, and $\Xi\in\mathcal D^{1,2}_{rad}(\R^d;\mathcal H)$, we have $\Xi\in L^{2^*}(\R^d;\mathcal H)$, with $2^*:=\frac{2d}{d-2}$, as well as $\Xi\in L^{2}(B_d(0,R);\mathcal H)$, for every ball $B_d(0,R)$ of $\R^d$. In view of the isomorphism
$$L^2(B_d(0,R)\times (-l_\lambda,l_\lambda))\simeq L^2(B_d(0,R);L^2(-l_\lambda,l_\lambda)),$$
we deduce that $\xi \in L^2(B_d(0,R)\times (-l_\lambda,l_\lambda))$. Similarly, since $ \Xi_{x_1},\ldots,\Xi_{x_d}$ belong to $L^2(\R^d;L^2(-l_\lambda,l_\lambda))$, it follows that the weak derivatives $\xi_{x_1},\ldots,\xi_{x_d}$ exist and belong to $L^2(\R^{d}\times(-l_\lambda,l_\lambda))$. Next, using \eqref{ww2}, we get
\begin{align*}
\int_{B_d(0,R)\times(-l_\lambda,l_\lambda)}\frac{1}{2}\Big|\frac{d [\Xi(y)]}{d x_{d+1}}(x_{d+1})\Big|^2dx &=\int_{B_d(0,R)}\mathcal W(\Xi)+c \int_{B_d(0,R)\times(-l_\lambda,l_\lambda)}|\xi(x)|^2dx<\infty.
\end{align*}
This implies that the derivative $\xi_{x_{d+1}}$ exists and belongs to $L^2(B_d(0,R)\times(-l_\lambda,l_\lambda))$.

(ii) On the other hand, given $\phi\in  H^1_{0,rad}(B_d(0,R)\times (-L,L))$, the corresponding map $\Phi$ belongs to $H^1(\R^d;L^2((-l_\lambda,l_\lambda)))$ which is embedded in $ L^{2^*}(\R^d;L^2((-l_\lambda,l_\lambda))$ (cf. \cite[Theorem 4.15]{kreuter}). Since $\Phi$ is radial, it follows that $\Phi, \, \Xi+\Phi\in\mathcal D^{1,2}_{rad}(\R^d;\mathcal H)$. Moreover, assuming that  $\xi, \, \phi\in  L^\infty(\R^d\times (-l_\lambda,l_\lambda))$, we have the inequality
\begin{multline}\label{mult11}
\int_{\R^d}|\mathcal W(\Xi+\Phi)-\mathcal W(\Xi)|\leq\int_{B_d(0,R)\times(-L,L)}\frac{1}{2}|\phi_{x_{d+1}}|^2+| \xi_{x_{d+1}} || \phi_{x_{d+1}}|\\
+\int_{B_d(0,R)\times(-L,L)}|f(x_{d+1},(\xi+\phi)(x))-f(x_{d+1},\xi(x))|dx,
\end{multline}
where $f$ is defined in \eqref{deff}, and the integrand in \eqref{mult11} is bounded. This proves that $\mathcal W(\Xi+\Phi)\in L^1(\R^d)$.

\end{proof}
\underline
{Step 3}: Let $V$ be the minimizer provided by Lemma \ref{lem0}, and let $v(x):=[V(y)](x_{d+1})$, with $x=(x_1, \ldots,x_d,x_{d+1})\in\R^d\times(-l_\lambda,l_\lambda) $, and $y=(x_1, \ldots,x_d)\in\R^d$.  Then, we have $-\rho\leq v(x)\leq 0$, and $v\in H^1(B_d(0,R)\times(-l_\lambda,l_\lambda) )$, for every ball  $B_d(0,R)$ of $\R^d$ (cf. Lemma \ref{lem1}). We prove below that $v$ inherits from $V$ a minimality property, and deduce that after rescaling, $v$ gives rise to a classical solution $\bar v$ of \eqref{pde}. 

\

Our first task is to study the minimization problem solved by $v$. In view of Lemma \ref{lem1}, given $R>0$ and $0<L<l_\lambda$, the function $v$ is a minimizer of functional $$S(w):=\int_{B_d(0,R)\times (-L,L)}\frac{1}{2}|\nabla_y w(x)|^2 dx,$$ in the class $$\mathcal C=\{w=v+\phi:\,  \phi \in   H^1_{0,rad}(B_d(0,R)\times (-L,L))\cap L^\infty(B_d(0,R)\times (-L,L)), \,  F(w)\leq 0\},$$
where 
\begin{align*}
F(w):&=\int_{\R^d} (\mathcal W(V+\Phi)-\mathcal W(V))dy\\
&=\int_{B_d(0,R)\times(-L,L)}\big[\frac{1}{2}|\phi_{x_{d+1}}|^2+ v_{x_{d+1}} \phi_{x_{d+1}}+f(x_{d+1},(v+\phi)(x))-f(x_{d+1},v(x))\big]dx
\end{align*}
(cf. \eqref{deff} and Lemma \ref{lem1} for the definitions of $f$ and $\Phi$).

Next, we define the continuous linear functionals on $H^1_{0,rad}(B_d(0,R)\times (-L,L))$:
$$G_1(\phi)=\int_{\R^{d}\times(-l_\lambda,l_\lambda)}\big(v_{x_{d+1}}(x)\phi_{x_{d+1}}(x)+\big[ W'(e_\lambda(x_{d+1})+v(x))-W'(e(x_{d+1}))\big]\phi(x)\big) dx,$$
and $$G_2(\phi)=\int_{\R^{d}\times(-l_\lambda,l_\lambda)}(v_{x_1} \phi_{x_1}+\ldots  +v_{x_d}\phi_{x_d} )dx,$$
where $\phi\in  H^1_{0,rad}(B_d(0,R)\times (-L,L))$, is extended to a map of $H^1(\R^{d}\times(-l_\lambda,l_\lambda))$ by setting $\phi\equiv 0$ on $\R^{d}\times(-l_\lambda,l_\lambda)\setminus B_d(0,R)\times(-L,L)$.
Given $  \phi \in   H^1_{0,rad}(B_d(0,R)\times (-L,L))\cap L^\infty(B_d(0,R)\times (-L,L))$, one can see that
\begin{equation}\label{der1}
\frac{d}{dt}F(v+t\phi)\Big|_{t=0}=G_1(\phi).
\end{equation}

In the next lemma we show that minimizing functional $S$ under the constraint $F\leq 0$, provides a Lagrange multiplier for the functionals $G_1$ and $G_2$.
\begin{lemma}\label{recover2} For $R>0$ and $L\in(0,l_\lambda)$ large enough, there exists a constant $\mu>0$ (independent of $R$ and $L$) such  that $\mu G_2+G_1=0$.
\end{lemma}
\begin{proof}
Since $\int_{\R^d}\|\nabla V(y)\|^2_{\mathcal{H}^d}dy=\int_{\R^d\times(-l_\lambda,l_\lambda)}|\nabla_y v(x)|^2dx>0$, it holds $\int_{B_d(0,R)\times(-L,L)}|\nabla_y v(x)|^2dx>0$, for $R>0$ and $L\in(0,l_\lambda)$ large enough. Under this assumption, our first claim is that $G_2\not\equiv 0$. Indeed, if $G_2 \equiv 0$, the map $v$ which is radial with respect to $y$ would satisfy $\Delta_y v(y,x_{d+1})=0$ on $B_d(0,R)\times(-L,L)$ (cf. the principle of symmetric criticality in \cite{palais}). Hence, we would obtain that $v(y,x_{d+1})=A(x_{d+1})+B(x_{d+1})|y|^{2-d}$, for some functions $A,B:\R\to\R$. However, the integrability of $|\nabla_y v|^2$ on $B_d(0,R)\times (-L,L)$, implies that $B\equiv 0$, and $\nabla_y v \equiv 0$ on $B_d(0,R)\times (-L,L)$, which is a contradiction.

Similarly, we establish that $G_1\not\equiv 0$, for $R>0$ and $L\in(0,l_\lambda)$ large enough. To prove this, we assume by contradiction that there exists a sequence $(R_i,L_i)\to(\infty,l_\lambda)$, such that $G_1\equiv 0$ on $B_d(0,R_i)\times (-L_i,L_i)$. This implies that for a.e. $y\in\R^d$, $v$ would solve the equation 
$$\frac{\partial^2 v}{\partial x^2_{d+1}}(y,x_{d+1})=W'(e_\lambda(x_{d+1})+v(y,x_{d+1}))-W'(e_\lambda(x_{d+1})) \text{ on } (-l_\lambda,l_\lambda).$$
That is, for a.e. $y\in\R^d$, the function $(-l_\lambda,l_\lambda)\ni s\mapsto \tilde e_y(s):= e_\lambda(s)+v(y,s)$ would be a solution of the O.D.E. $\tilde e''(s)=W'(\tilde e(s))$, satisfying the following conditions:
\begin{subequations}
\begin{equation}\label{ra1}
\text{$V(y)=\tilde e_y-e_\lambda\in H^1_0(-l_\lambda,l_\lambda)$ for a.e. $y\in\R^d$, and }\lim_{|s|\to l_\lambda}\tilde e_y(s)=+\infty,
\end{equation}
\begin{equation}\label{ra2}
\lim_{|y|\to \infty}\|\tilde e_y-e_\lambda\|_{L^2(-l_\lambda,l_\lambda)}=0\text{, since $\lim_{|y|\to \infty}\|V(y)\|_{L^2(-l_\lambda,l_\lambda)}=0$.}
\end{equation}
\end{subequations}
Below, we show that this does not occur. Indeed, if $l_\lambda<\infty$, Proposition \ref{prop1} implies that a solution $\tilde e\neq e_\lambda$ satisfying \eqref{ra1}, takes nonpositive values. Thus, it cannot become arbitrary close to $e_\lambda$ in $L^2(-l_\lambda,l_\lambda)$, and condition \eqref{ra2} is not fullfilled, since the map $(0,\infty)\ni |y|\mapsto V(y)\in\mathcal H$ (which belongs to $W^{1,2}_{loc}((0,\infty),L^2(-l_\lambda,l_\lambda))$) is continuous, and $V\not\equiv 0$. On the other hand, when $l_\lambda=\infty$, we know that $v\leq 0$, and $\tilde e_y\leq e_\lambda$. As previously, we claim that a solution $\tilde e<e_\lambda$ satisfying \eqref{ra1}, takes nonpositive values. To check this, it suffices to show that condition \eqref{ra1} is not fullfilled by the solutions $e_{\tilde\lambda}$, with $\tilde \lambda \in(0,\lambda)$. Indeed, in view of Proposition \ref{prop1}, we have $e_{\tilde \lambda}<e_\lambda \Longrightarrow W'(e_{\tilde\lambda}(s))< W'(e_\lambda(s))$, $\forall s\geq 0$. Consequently, $e_\lambda-e_{\tilde\lambda}$ is strictly convex on $[0,\infty)$, and since $e'_\lambda(0)=e'_{\tilde\lambda}(0)=0$, we deduce that $\lim_{s\to\infty}(e_\lambda-e_{\tilde\lambda})(s)=\infty$, which proves our claim. Finally, by reproducing the above continuity argument, we conclude that condition \eqref{ra2} is again violated.

Next, assuming that $R>0$ and $L\in(0,l_\lambda)$ are large enough, we prove that
\begin{equation}\label{cla1}
\forall \phi\in H^1_{0,rad}(B_d(0,R)\times (-L,L)):  \ G_1(\phi)<0\Longrightarrow G_2(\phi)\geq 0.
\end{equation}
Indeed, given $\phi\in H^1_{0,rad}(B_d(0,R)\times (-L,L))$ such that $G_1(\phi)<0$, we consider the sequence $\{\phi_j\}_{j\in\mathbb{N}}$:
\begin{equation*}
\phi_j(x)=\begin{cases}
j&\text{ when } \phi(x)\geq j,\\
\phi(x) &\text{ when } |\phi(x)|\leq j,\\
-j&\text{ when } \phi(x)\leq -j,
\end{cases}
\end{equation*}
which converges to $\phi$ in $H^1_{0,rad}(B_d(0,R)\times (-L,L))$. Consequently, for $j$ large enough it holds $G_1(\phi_j)<0$, and in view of \eqref{der1}, we have $F(v+t\phi_j)<0$, provided that $0<t\ll 1$ is small enough.
Thus, the minimality  of $v$ implies that $S(v+t\phi_j)\geq S(v)$, for $0<t\ll 1$, and we conclude that
\begin{equation}\label{der2}
\frac{d}{dt}S(v+t\phi_j)\Big|_{t=0}=G_2(\phi_j)\geq 0.
\end{equation}
By letting $j\to\infty$, we obtain $G_2(\phi)\geq 0$, which establishes \eqref{cla1}. Moreover, since $G_2\neq 0$, it follows from \eqref{cla1} 
that $G_1(\phi)<0\Longrightarrow G_2(\phi)>0$, and both linear functionals $G_1$ and $G_2$ are proportional. Let $\mu\in\R$ be such that $\mu G_2+G_1=0$, and let $\phi$ be a test function such that $G_1(\phi)<0$. One can see that $\mu=-\frac{G_1(\phi)}{G_2(\phi)}>0$ is independent of $R$ and $L$ (large enough).
This completes the proof of Lemma \ref{recover2}.
\end{proof}

So far we established that
\begin{multline}
0=\int_{\R^{d}\times(-l_\lambda,l_\lambda) }\big(\mu(v_{x_1}\cdot \phi_{x_1}+\ldots  +v_{x_d}\cdot \phi_{x_d} )+v_{x_{d+1}}\cdot\phi_{x_{d+1}}\big)dx\\
+\int_{\R^{d}\times(-l_\lambda,l_\lambda)}(W'(e(x_{d+1})+v(x))-W'(e(x_{d+1}))\phi(x)\big) dx, \ \forall \phi\in\mathcal D_{rad}(\R^{d}\times (-l_\lambda,l_\lambda)), \end{multline}
where $\mathcal D_{rad}(\R^{d}\times (-l_\lambda,l_\lambda))$ is the subspace of test functions which are radial with respect to $y$. Setting $ v_0(x)=v(\mu^{-\frac{1}{2}}y,x_{d+1})$, we deduce in view of the principle of symmetric criticality (cf. \cite{palais}) that
$$\Delta v_0(x)= W'(e(x_{d+1})+v_0(x))-W'(e(x_{d+1})) \text{ holds weakly in } \R^{d}\times(-l_\lambda,l_\lambda).$$
Therefore, $\bar v(x):=v_0(x)+e(x_{d+1})$ is a weak solution of \eqref{pde}. Moreover, since $\bar v$ is locally bounded, it follows from elliptic regularity that $\bar v \in C^2(\R^{d}\times (-l_\lambda,l_\lambda))$.

\

\underline
{Step 4}:
In the next Proposition, we study the asymptotic behaviour of solutions $u\in C^{2}(\R^d\times(-l_\lambda,l_\lambda))$ of \eqref{pde} that, like $\bar v$, satisfy assumptions \eqref{propu}.

\begin{proposition}\label{AS}
Let $u\in C^{2}(\R^d\times(-l_\lambda,l_\lambda))$ be a solution of \eqref{pde} satisfying \eqref{propu}, and $u(x_1,\ldots,x_{d+1})\not\equiv e_\lambda(x_{d+1})$. Then, the function $\xi(x_1,\ldots,x_{d+1})=u(x_1,\ldots,x_{d+1})-e_\lambda(x_{d+1})$ has the following properties:
\begin{itemize} 
\item[(i)] $\xi$ is negative and bounded,
\item[(ii)] $\lim_{|x_{d+1}|\to l_\lambda}\xi (y,x_{d+1})=0$, uniformly in $y=(x_1,\ldots,x_{d})\in\R^d$,
\item[(iii)] $\lim_{|y|\to\infty}\xi(y,x_{d+1})=0$, uniformly in $x_{d+1}\in(-l_\lambda,l_\lambda)$.
\end{itemize}
\end{proposition}
\begin{proof}
By assumption, the map $[\Xi(y)](x_{d+1})=\xi(y,x_{d+1})$, satisfies $\mathcal W(\Xi)\in L^1(\R^d)$. Consequently, there exists a sequence $|y_n|\to\infty$, such that $\lim_{n\to\infty}\mathcal W(\Xi(y_n))=0$. Using also the asymptotic property of maps in $\mathcal D^{1,2}_{rad}(\R^d;\mathcal H)$ (respectively $H^{1}_{rad}(\R^2;\mathcal H)$), we get $\lim_{n\to\infty} \|\Xi(y_n)\|_{L^2(-l_\lambda,l_\lambda)}=0$ (cf. Remark \ref{decay}). Finally, in view of \eqref{ww2}, we deduce that $\lim_{n\to\infty} \|\Xi(y_n)\|_{H^1(-l_\lambda,l_\lambda)}=0$, and $\lim_{n\to\infty} \|\Xi(y_n)\|_{L^\infty(-l_\lambda,l_\lambda)}=0$. On the other hand, when $l_\lambda<\infty$, the integrability of $\mathcal W(\Xi)$, also implies that $\mathcal W(\Xi(y))\in H^1_0(-l_\lambda,l_\lambda)$ for a.e. $y\in\R^d$, thus one can see that $\xi=0$ holds on $\R^d\times\{\pm l_\lambda\}$, in the sense of the trace. Gathering the previous results, we are going to check that $\xi\leq 0$. Indeed, given $\epsilon>0$, we have $\|\Xi(y_n)\|_{L^\infty(-l_\lambda,l_\lambda)}\leq\epsilon$, for $n\geq N_0$ large enough. Therefore, setting $r_n=|y_n|$, we obtain that $\xi\leq \epsilon$, on the boundary of the cylinders $B_d(0,r_n)\times (-l_\lambda,l_\lambda)$, for $ n\geq N_0$. To conclude, we apply the maximum principle to the function $(\xi-\epsilon)^+\in  H^1_0(B_d(0,r_n)\times (-l_\lambda,l_\lambda))$ (cf. Lemma \ref{lem1}). Since it holds $\Delta \xi(x)=W'(e_\lambda(x_{d+1})+\xi(x))-W'(e(x_{d+1}))\geq 0$, when $\xi(x)\geq 0$, Kato's inequality implies that the function  $(\xi-\epsilon)^+$ is subharmonic. That is, we have $\int_{B_d(0,r_n)\times (-l_\lambda,l_\lambda)}\nabla(\xi-\epsilon)^+\cdot \nabla\phi\leq 0$, $\forall \phi\in H^1_0(B_d(0,r_n)\times (-l_\lambda,l_\lambda))$, such that $\phi\geq 0$. In particular, taking $\phi=(\xi-\epsilon)^+$, we get that $\xi\leq\epsilon$ on $B_d(0,r_n)\times (-l_\lambda,l_\lambda)$, for $ n\geq N_0$, i.e. $\xi\leq\epsilon$ on $\R^d\times (-l_\lambda,l_\lambda)$. Finally, letting $\epsilon\to 0$, we deduce that $\xi\leq 0$. The strict inequality $\xi<0$ follows again from the maximum principle, since it holds $\Delta \xi(x)=c(x)\xi(x)\geq c^+(x)\xi(x)$, with $c(x)=\int_0^1W''(e_\lambda(x_{d+1})+s\xi(x))ds$, and $\xi\not\equiv 0$.

Next, we prove that given a constant $L\in(0,l_\lambda)$, $\xi$ is bounded on $\R^d\times[-L,L]$. Our first claim is that for a.e. $x_{d+1}\in(-l_\lambda,l_\lambda)$, the radial function $\R^d\ni y\mapsto \xi(y,x_{d+1})$ is bounded. In dimension $d=2$, this follows from the fact that $\xi\in  H^{1}(\R^2\times(-l_\lambda,l_\lambda))$ (cf. Lemma \ref{lem1}), thus for a.e. $x_3$ the functions $\R^2\ni y\mapsto \xi(y,x_3)$ also belong to $H^{1}(\R^2)$, and converge to $0$, as $|y|\to\infty$  (cf. Remark \ref{decay} or \cite[Lemma A. II.]{BerLionsI}). On the other hand, in dimensions $d\geq 3$, it holds  $\nabla _y\xi\in  L^{2}(\R^d\times(-l_\lambda,l_\lambda))$ (cf. the proof of Lemma \ref{lem1}), thus for a.e. $x_{d+1}$ the functions $\R^d\ni y\mapsto \xi(y,x_{d+1})$ satisfy $\int_{\R^d}|\nabla _y\xi(y,x_{d+1})|^2<\infty$, or equivalently $\int_1^\infty r^{d-1}|\xi_r(r,x_{d+1})|^2dr<\infty$, if we set $r=|y|$, and $\xi_r(r,x_{d+1})=\nabla_y\xi(y,x_{d+1})\cdot\frac{y}{|y|}$. Consequently, we get for $j=1,2,3,\ldots$:
\begin{equation*}
j^{d-1}\int_{j^2}^{(j+1)^2}|\xi_r(r,x_{d+1})|dr\leq \int_{j^2}^{(j+1)^2}r^\frac{d-1}{2}|\xi_r(r,x_{d+1})|dr\leq\Big[\int_{j^2}^{(j+1)^2} r^{d-1}|\xi_r(r,x_{d+1})|^2dr\Big]^{1/2}(2j+1)^{1/2}.
\end{equation*}
This implies that $\int_{j^2}^{(j+1)^2}|\xi_r(r,x_{d+1})|dr=O(j^{\frac{3}{2}-d})$, and $\int_{1}^\infty|\xi_r(r,x_{d+1})|dr<\infty$, which proves our claim. To conclude that $\sup_{\R^d\times[-L,L]}|\xi|<\infty$, we choose constants $l^\pm$ so that $-l_\lambda<l^-<-L<L<l^+<l_\lambda$, and $S_0:=\sup_{\R^d\times\{l^-,l^+\}}|\xi|<\infty$. There also exists an integer $N_1$, such that $\sup_{\partial B_d(0,r_n)\times (-l_\lambda,l_\lambda)}|\xi|\leq |\zeta'|$, for $n\geq N_1$. Finally, setting $S_1:=\max\{S_0,|\zeta'|+e_\lambda(l^\pm) \}$, we have $-\xi\leq S_1$, on the boundary of the cylinders $B_d(0,r_n)\times (-l^-,l^+)$, for $ n\geq N_1$, and $\Delta(-\xi)(x)\geq 0$, at interior points where $-\xi(x)\geq S_1$ (cf. assumption \eqref{hh3}). Since the function $(-\xi-S_1)^+$ is subharmonic in $B_d(0,r_n)\times (-l^-,l^+)$ by Kato's inequality, it follows that $-\xi\leq S_1$ in $B_d(0,r_n)\times (-l^-,l^+)$. Letting $n\to\infty$, we deduce that  $-\xi\leq S_1$ in $\R_d\times (-L,L)$.

To establish (ii), we notice that in view of \eqref{growW}, there exists $l^*\in (0,l_\lambda)$ such that $W'(e_\lambda(l^*))\geq \max_{[\zeta',0]}W'$. Moreover, $-\xi$ is subharmonic in the region $\R^d\times ((-l_\lambda,-l^*)\cup (l^*,l_\lambda))$. 

We first derive (ii) in the case where $l_\lambda=\infty$. Our claim is that for any sequence $x_n=(y_n,z_n)\in\R^d\times\R$ such that $\lim_{n\to\infty}|z_n|=\infty$, it holds $\lim_{n\to\infty}\|\xi\|_{L^2(B_{d+1}(x_n,1))}=0$. This is clear, if $y_n$ is bounded, since we know that $\xi \in L^2(B_d(0,R)\times \R)$, $\forall R>0$ (cf. Lemma \ref{lem1}). On the other hand, if $\lim_{n\to\infty}|y_n|=\infty$, we still have 
$\|\xi\|_{L^2(B_{d+1}(x_n,1))}^2\leq \int_{B_d(y_n,1)}\|\Xi (y)\|_{L^2(\R)}^2dy\to 0$, as $n\to\infty$, in view of Remark \ref{decay}. Consequently, we also obtain $\lim_{n\to\infty}\|\xi\|_{L^1(B_{d+1}(x_n,1))}=0$, and using the mean-value property of subharmonic functions, we deduce that $\lim_{n\to\infty}\xi(x_n)=0$, which proves the uniform convergence in (ii).

In the case where $l_\lambda<\infty$, we examine, without loss of generality, only the convergence as $x_{d+1}\to l_\lambda$, and  take $l^+\in (l^*,l_\lambda)$, such that  $S_2:=\sup_{\R^d\times\{l^+\}}|\xi|<\infty$. Next, given $\epsilon>0$, we consider as previously the cylinders $B_d(0,r_n)\times (-l_\lambda,l_\lambda)$, such that $|\xi|\leq\epsilon$ on $\partial B_d(0,r_n)\times (-l_\lambda,l_\lambda)$, for $ n\geq N_0$. Finally, we apply the maximum principle to the subharmonic function
$$\psi(y,x_{d+1})=-\xi(x)-\epsilon-S_2\frac{l_\lambda-x_{d+1}}{l_\lambda-l^+} $$
in the cylinder $\Omega_n:= B_d(0,r_n)\times (l^*,l_\lambda)$. Since it holds $\psi\leq 0$ on $\partial \Omega_n$, we obtain that $\psi\leq 0$ in $ \Omega_n$, $\forall n\geq N_0$, i.e. $\psi\leq 0$ in $\R^d\times (l^*,l_\lambda)$. Thus, letting $\epsilon\to 0$, we get the bound 
\begin{equation}\label{bound111}
|\xi(x)|\leq S_2\frac{l_\lambda-x_{d+1}}{l_\lambda-l^+} \text{ in } \R^d\times (l^*,l_\lambda),
\end{equation}
from which follows the uniform convergence in (ii) as $x_{d+1}\to l_\lambda$. This completes the proof of (ii) and also of the boundedness of $\xi$ in $\R^d\times (-l_\lambda,l_\lambda)$.

To establish the uniform convergence in (iii), it suffices in view of (ii), to check that for any sequence $x_n=(y_n,z_n)\in\R^d\times [-L,L]$ (with $0<L<l_\lambda$) such that $\lim_{n\to\infty}|y_n|=\infty$, it holds $\lim_{n\to\infty}\xi(x_n)=0$. Indeed, using Remark \ref{decay}, we can see that given $0<\eta<l_\lambda-L$, we have $\lim_{n\to\infty}\|\xi\|_{L^2(B_{d+1}(x_n,\eta))}=0$. Moreover, since $\xi$ is bounded, we obtain $\lim_{n\to\infty}\|\xi\|_{L^p(B_{d+1}(x_n,\eta))}=0$, for any $p>2$. Setting $g(x):=\Delta\xi(x)= W'(e(x_{d+1})+\xi(x))- W'(e(x_{d+1}))$, it also follows that  $\lim_{n\to\infty}\|g\|_{L^p(B_{d+1}(x_n,\eta))}=0$, $\forall p>2$. Thus, we can apply \cite[Theorem 8.17]{gilbarg} to conclude that $\lim_{n\to\infty}\xi(x_n)=0$.
\end{proof}

\underline
{Step 5}: Finally, we derive a Pohozaev identity for solutions $u\in C^{2}(\R^d\times(-l_\lambda,l_\lambda))$ of \eqref{pde} satisfying \eqref{propu}, under the extra assumptions \eqref{growthw12}, when $l_\lambda<\infty$. These conditions allow us to upgrade estimate \eqref{bound111}, and pass to the limit as $L\to l_\lambda$, in formula \eqref{pohoz2}. Then, we conclude that the solution $\bar v$ has the ground state property.

\begin{proposition}\label{AS2}
Let $u\in C^{2}(\R^d\times(-l_\lambda,l_\lambda))$ be a solution of \eqref{pde} satisfying \eqref{propu}. We suppose that either $l_\lambda=\infty$, or $l_\lambda<\infty$ and  \eqref{growthw12} hold. Then, we have 
\begin{itemize}
\item[(i)] $\int_{\R^{d}}\big(\big(1-\frac{d}{2}\big)\|\nabla \Xi(y)\|^2_{\mathcal H^d}-d\mathcal W(\Xi(y))\big)dy=0$ (Pohozaev identity),
\item[(ii)] $\mathcal E( u)=\frac{1}{d}\int_{\R^{d}}\|\nabla \Xi(y)\|^2_{\mathcal H^d}$, 
\item[(iii)] $\mathcal E( u)=-\frac{2}{d-2}\int_{\R^d}\mathcal W(\Xi(y))dy$, when $d\geq3$.
\end{itemize}

\end{proposition}

\begin{proof}
We prove the Pohozaev identity, from which (ii) and (iii) above are straightforward. In the case where $l_\lambda=\infty$, we know that $\xi\in H^1(B_d(0,R)\times\R)$, $\forall R>0$, $\nabla_y\xi=(\xi_1,\ldots,\xi_d)\in L^2(\R^d\times\R)$ (cf. Lemma \ref{lem1} and its proof), and $\mathcal W(\Xi)\in L^1(\R^d)$. Consequently, there exists a sequence $R_n\to \infty$, such that $\int_{\partial B_d(0,R_n)\times\R }|\nabla\xi|^2<\infty$, and $\lim_{n\to\infty}R_n\int_{\partial B_d(0,R_n)}\big(|\nabla \Xi|^2+\mathcal W(\Xi)\big)=0$. In view of \eqref{ccc}, and the bound
\begin{equation}\label{boundd}
\int_\R f^+(x_{d+1},\xi(x))dx_{d+1}\leq c\|\Xi(y)\|^2_{L^2(\R)}+\mathcal W(\Xi(y))
\end{equation}
(cf. \eqref{deff} for the definition of $f$), we also have 
$\int_\R |f(x_{d+1},\xi(x))|dx_{d+1}<\infty$, when $|y|=R_n$, as well as 
$\int_{B_d(0,R_n)\times \R} |f(x_{d+1},\xi(x))|dx<\infty$. Moreover, for fixed $R_n$, there exists a sequence $L_k\to \infty$, such that $\lim_{k\to\infty}\int_{B_d(0,R_n)\times\{\pm L_k\} }|\nabla\xi|^2=0$. Therefore, passing to the limit in formula \eqref{pohoz2}, as $L_k\to\infty$, we get
\begin{equation}\label{pos1}
\int_{B_d(0,R_n)}\Big[\frac{2-d}{2}\|\nabla\Xi(y)\|^2_{\mathcal H^d} -d\mathcal W(\Xi(y))\Big]dy=R_n\int_{\partial B_d(0,R_n)}\big(\frac{1}{2}|\nabla \Xi|^2-\mathcal W(\Xi)\big).
\end{equation}
Finally, passing to the limit in formula \eqref{pos1}, as $R_n\to\infty$, we deduce (i) above.

In the case where $l_\lambda<\infty$, condition \eqref{growthw2} implies that it holds $- \kappa_1\leq \frac{W'''(u)}{W''(u)}\leq  \kappa_2$, as $u\to\infty$, for constants $\kappa_1,\kappa_2>0$. After an integration of these inequalities we get
\begin{equation}\label{boundd2}
e^{- \kappa_2(b-a)}W''(b)\leq W''(a)\leq W''(b)e^{ \kappa_1(b-a)}, \text{  for $b>a$ large enough}. 
\end{equation}
We also notice that the function $|\xi|>0$ satisfies
$$\Delta |\xi|(x)= W'(e(x_{d+1}))-W'(e_\lambda(x_{d+1})-|\xi|(x))=W''(e_\lambda(x_{d+1})-\theta(x)|\xi|(x))|\xi|(x),$$  with $0\leq \theta(x)\leq 1$. Moreover, we know that $\lim_{|x_{d+1}|\to l_\lambda}|\xi|(x)=0$. Thus, given $\epsilon\in (0,1)$ (that will be chosen later), we can ensure by taking $L_\epsilon \in (0,l_\lambda)$ large enough, that
 $e^{-\kappa_2\|\xi\|_{L^\infty(\R^d\times(L_\epsilon,l_\lambda))}}<1-\epsilon$, and $e^{ \kappa_1\|\xi\|_{L^\infty(\R^d\times(L_\epsilon,l_\lambda))}}<1+\epsilon$.
Consequently, we have for $L_\epsilon<|x_{d+1}|<l_\lambda$: 
\begin{equation}\label{boundd3}
(1-\epsilon) W''(e_\lambda(x_{d+1}))|\xi|(x)\leq \Delta |\xi|(x)\leq (1+\epsilon) W''(e_\lambda(x_{d+1}))|\xi|(x), 
\end{equation}
as well as
\begin{equation}\label{boundd3b}
\Delta |\xi|^\frac{1}{1-\epsilon}(x)\geq W''(e_\lambda(x_{d+1}))|\xi|^\frac{1}{1-\epsilon}(x). 
\end{equation}

Next, we consider the comparison function
$\psi(s)=e'_\lambda(s)\int_{s}^{l_\lambda}\frac{dt}{(e'_\lambda(t))^2}$ for $s\in(0,l_\lambda)$, which satisfies $\psi''(s)=W''(e_\lambda(s))\psi(s)$. 
Our claim is that
\begin{equation}\label{claimpsi1}
\lim_{s\to l_\lambda}\frac{\psi(s)}{(l_\lambda-s)^\frac{3}{2}}=0.
\end{equation}
Indeed, we have seen in the proof of Proposition \ref{prop1} that  $e_\lambda'(s)=\sqrt{2(W(e_\lambda(s))-W(\lambda))}$, while $l_\lambda-s=\int
_{e_\lambda(s)}^\infty \frac{dt}{\sqrt{2(W(t)-W(\lambda))}}$. Therefore, we obtain by L'Hospital's rule 
\begin{equation}\label{cla11}
\lim_{s\to l_\lambda}\frac{(e_\lambda'(s))^{-2}}{l_\lambda-s}=\lim_{u\to\infty}\frac{[2(W(u)-W(\lambda))]^{-1}}{\int_u^\infty [2(W(t)-W(\lambda))]^{-\frac{1}{2}}dt}=\lim_{u\to\infty}\frac{2W'(u)}{[2(W(u)-W(\lambda))]^{\frac{3}{2}}}=0,
\end{equation}
since $\frac{W'(u)}{W(u)}$ is bounded as $u\to\infty$ (cf. \eqref{growthw1}), and $\lim_{u\to\infty}W(u)=\infty$.
Moreover, $e'_\lambda$ is increasing on $(0,l_\lambda)$, thus it holds $0<\psi(s)\leq\frac{l_\lambda-s}{e'_\lambda(s)}=o(( l_\lambda-s)^\frac{3}{2})$, as $s\to l_\lambda$. Finally, since $\psi$ is convex and $\psi'(l_\lambda)=0$, we obtain
\begin{equation*}
\psi'(s)=e''_\lambda(s)\int_{s}^{l_\lambda}\frac{dt}{(e'_\lambda(t))^2}-\frac{1}{e'_\lambda(s)}=\frac{e''_\lambda(s)\psi(s)-1}{e'_\lambda(s)}\leq\lim_{t\to l_\lambda}\psi'(t)=0,
\end{equation*}
and
\begin{equation}\label{psiprop3}
e''_\lambda(s)\psi(s)=W'(e_\lambda(s))\psi(s)\leq 1.
\end{equation}

In view of what precedes, we can apply the maximum principle (cf. \cite[Lemma 2.1]{beres}) to the functions $|\xi|^\frac{1}{1-\epsilon}$ and $x\mapsto \psi(x_{d+1})$ in the domain $\Omega_\epsilon:=\R^d\times (L_\epsilon,l_\lambda)$. Since $\xi$ is bounded on $\R^d\times \{L_\epsilon\}$, while $\xi=0$ on $\R^d\times \{l_\lambda\}$, we deduce the bounds:
\begin{equation}\label{boundd4}
 |\xi|(x)\leq O(\psi^{1-\epsilon}(x_{d+1}))=o((l_\lambda-s)^\frac{3(1-\epsilon)}{2}), \  \forall x \in  \Omega_\epsilon,
\end{equation}
\begin{equation}\label{boundd7}
\Delta |\xi|(x)\leq O(W''(e_\lambda(x_{d+1}))\psi^{1-\epsilon}(x_{d+1})), \  \forall x \in  \Omega_\epsilon. 
\end{equation}
We also need to show that
\begin{equation}\label{boundd8}
(l_\lambda -x_{d+1})\Delta |\xi|(x)\to 0, \text{ as } x_{d+1}\to l_\lambda.
\end{equation}
In the case where $\lim_{u\to\infty}\frac{W(u)}{u^{2+\gamma}}=+\infty$, for some $\gamma\in(0,1)$ (cf. \eqref{extrag}), we obtain as previously by L'Hospital's rule 
\begin{equation}\label{cla112}
\lim_{s\to l_\lambda}\frac{(e_\lambda'(s))^{-\frac{\gamma}{2\gamma+4}}}{l_\lambda-s}=\lim_{u\to\infty}\frac{[2(W(u)-W(\lambda))]^{-\frac{\gamma}{4\gamma+8}}}{\int_u^\infty [2(W(t)-W(\lambda))]^{-\frac{1}{2}}dt}=\lim_{u\to\infty}\frac{2\gamma W'(u)}{(4\gamma+8)[2(W(u)-W(\lambda))]^{\frac{3\gamma+4}{4\gamma+8}}}=\infty,
\end{equation}
since we have $W'(u)\geq\frac{W(u)}{u}$ on $(0,\infty)$ by the convexity of $W$, and thus
$$\frac{W'(u)}{(W(u)-W(\lambda))^{\frac{3\gamma+4}{4\gamma+8}}}\geq \frac{W'(u)}{(W(u))^{\frac{3\gamma+4}{4\gamma+8}}}\geq  \frac{(W(u))^\frac{\gamma+4}{4\gamma+8}}{u}\gg u^{\frac{\gamma}{4}}, \text{ as } u\to\infty.$$
This proves that $(e_\lambda'(s))^{-2}\geq (l_\lambda-s)^\frac{4\gamma+8}{\gamma}$, and $\psi(s)\geq\int_s^{l_\lambda}\frac{ds}{(e'_\lambda(s))^2}\geq \frac{\gamma} {5\gamma+8}(l_\lambda-s)^\frac{5\gamma+8}{\gamma}$, as $s\to l_\lambda$. By choosing $\epsilon<\min(\frac{\gamma} {5\gamma+8},\frac{1}{3})$, it follows that 
$\lim_{s\to l_\lambda}\frac{l_\lambda-s}{\psi^\epsilon(s)}=0$, and in view of \eqref{psiprop3}, \eqref{boundd7} and  \eqref{growthw1}, we have 
$$(l_\lambda -x_{d+1})\Delta |\xi|(x)\leq \frac{l_\lambda -x_{d+1}}{\psi^\epsilon(x_{d+1})}O\Big(\frac{W''(e_\lambda(x_{d+1})}{W'(e_\lambda(x_{d+1})}W'(e_\lambda(x_{d+1}))\psi(x_{d+1})\Big)\to 0,  \text{ as } x_{d+1}\to l_\lambda. $$
On the other hand, \eqref{boundd4} implies that 
 $\xi(x)=o((l_\lambda-s))$, thus by standard elliptic estimates (cf. \cite[\S 3.4.]{gilbarg}), we deduce that
\begin{equation}\label{boundd9}
\nabla \xi(x)\to 0, \text{ as } x_{d+1}\to l_\lambda.
\end{equation}

Similarly, in the case where $\limsup_{u\to\infty}\frac{W''(u)}{u^{1-\gamma}}=0$, for some $ \gamma\in(0,1)$ (cf. \eqref{extrag}), we choose $\epsilon=\min(\gamma,\frac{1}{3})$, and obtain as $x_{d+1}\to l_\lambda$:
$$W''(e_\lambda(x_{d+1}))\psi^{1-\epsilon}(x_{d+1})=\frac{(e_\lambda(x_{d+1}))^{1-\gamma}}{(e'_\lambda(x_{d+1}))^{1-\epsilon}}o(1)=o(1),$$
since $\frac{e_\lambda(x_{d+1})-\lambda}{e'_\lambda(x_{d+1})}\leq x_{d+1}\leq l_\lambda$, by the convexity of $e_\lambda$ on $(0,l_\lambda)$. Consequently, the bounds \eqref{boundd8} as well as $\xi(x)=o((l_\lambda-s))$ hold, and we still have the convergence in \eqref{boundd9}. Clearly, the same arguments apply to show that 
\begin{equation}\label{boundd10}
\nabla \xi(x)\to 0, \text{ as } x_{d+1}\to -l_\lambda.
\end{equation}

Finally, to derive the Pohozaev identity, we proceed as in the case where $l_\lambda=\infty$. In view of \eqref{boundd9} and \eqref{boundd10}, we can pass to the limit in formula \eqref{pohoz2}, as $L_k\to\infty$. Therefore, we get \eqref{pos1}, and next letting $R_n\to\infty$ in \eqref{pos1}, we deduce (i) above. 
\end{proof}

To complete the proof of Theorem \ref{thground}, it remains to establish the variational characterization of the solution $\bar v$ obtained in Step 3. We shall prove that given a solution $u\in C^{2}(\R^d\times(-l_\lambda,l_\lambda))$ of \eqref{pde} satisfying \eqref{propu}, and $u(x_1,\ldots,x_{d+1})\not\equiv e_\lambda(x_{d+1})$, it holds $\mathcal E(\bar v)\leq \mathcal E(u)$.  We also recall that $\bar v(x)=v_0(x)+e(x_{d+1})$, where $v_0(x)=v(\mu^{-\frac{1}{2}}y,x_{d+1})$, $\mu>0$, $v(x)=[V(y)](x_{d+1})$, and $V$ is the minimizer provided by Lemma \ref{lem0}. Setting $[V_0(y)](x_{d+1})=v_0(x)$, it is clear that $V_0(y)=V(\mu^{-\frac{1}{2}}y)$.

In dimensions $d\geq 3$, we have by Proposition \ref{AS2} (iii):
\begin{subequations}\label{comb}
\begin{equation}
\int_{\R^{d}}\|\nabla V_0(y)\|^2_{\mathcal H^d}dy=-\frac{2d}{d-2}\int_{\R^d}\mathcal W(V_0(y))dy,
\end{equation}
\begin{equation}
\int_{\R^{d}}\|\nabla\Xi(y)\|^2_{\mathcal H^d}dy=-\frac{2d}{d-2}\int_{\R^d}\mathcal W(\Xi(y))dy.
\end{equation}
\end{subequations}
Moreover, we know that $ V_0(y)=V(\mu^{-\frac{1}{2}}y)$, and the minimizer $V$ satisfies
\begin{align}\label{minpb1bis}
T=\int_{\R^{d}}\|\nabla V\|^2_{\mathcal H^d}=\min\left\lbrace \int_{\R^d}\dfrac{1}{2}\|\nabla \Xi\|_{\mathcal H^d}^2 \, :\Xi\in\mathcal A \right\rbrace, \text{ and } \int_{\R^d}\mathcal W( V)=-1.
\end{align}
Consequently, one can check that $$\frac{1}{2}\int_{\R^d}\|\nabla  V_0\|^2_{\mathcal H^d}= T \Big(-\int_{\R^d}\mathcal W(V_0)\Big)^{\frac{d-2}{d}}.$$
On the other hand, arguing as in \cite[Lemma 2.3]{brezis}, one can easily see by scaling (i.e. $\Xi(y)\to \Xi(\lambda y)$) that
\begin{equation*}
\frac{1}{2}\int_{\R^d}\|\nabla \Xi\|^2_{\mathcal H^d}\geq T \Big(-\int_{\R^d}\mathcal W(\Xi)\Big)^{\frac{d-2}{d}},
\end{equation*}
Combining \eqref{comb} with these relations, we deduce that $-\int_{\R^d}\mathcal W( V_0)\leq -\int_{\R^d}\mathcal W(\Xi)$, which implies in view of Proposition \ref{AS2} (iii) that 
$\mathcal E(\bar v)\leq\mathcal E( u)$. 

In dimension $d=2$, we have in view of Proposition \ref{AS2} (i) and (ii):
\begin{align*}
\mathcal E(\bar v)=\frac{1}{2}\int_{\R^{2}}\|\nabla V_0\|^2_{\mathcal H^2}=\frac{1}{2}\int_{\R^{2}}\|\nabla V\|^2_{\mathcal H^2}\leq \frac{1}{2}\int_{\R^{2}}\|\nabla\Xi\|^2_{\mathcal H^2}=\mathcal E(u),
\end{align*}
since $ V_0(y)=V(\mu^{-\frac{1}{2}}y)$, and $\int_{\R^2}\mathcal W(\Xi)=\int_{\R^2}\mathcal W(V_0)=0$.

\section{A Pohozaev identity for solutions of \eqref{pde} with cylindrical symmetry}\label{sec:4}
\begin{proposition}
Let $L>0$, let $\overline{B_d(0,R)}$ be the closed ball of $\R^d$, centered at $0$, with radius $R>0$, and let $u\in C^2(\overline{B_d(0,R)}\times [-L,L])$ be a solution of \eqref{pde}. Then, setting $y=(x_1,\ldots,x_d)$, $\nabla_y u=(u_{x_1},\ldots,u_{x_d})$, $r=|y|$, and $u_r=\nabla_y u\cdot \frac{y}{|y|}$, we have 
\begin{multline}\label{pohoz}
\int_{B_d(0,R)\times [-L,L]}\Big[\frac{2-d}{2}|\nabla_y u|^2-\frac{d}{2}|u_{x_{d+1}}|^2-dW(u)\Big]=R\int_{\partial B_d(0,R)\times [-L,L]}\Big[\frac{1}{2}|u_r|^2-\frac{1}{2}|u_{x_{d+1}}|^2-W(u) \Big]  \\
+\int_{B_d(0,R)\times \{L\}}r u_r u_{x_{d+1}} -\int_{B_d(0,R)\times \{-L\}}r u_r u_{x_{d+1}}.
\end{multline}
Assuming in addition that $u$ is cylindrically symmetric:
\begin{equation}\label{cyl}
\text{i.e.  }u(y,x_{d+1})=u(\tilde y,x_{d+1}), \forall (y,x_{d+1}), \, (\tilde y,x_{d+1})\in\overline{B_d(0,R)}\times [-L,L]), \text{ with } |y|=|\tilde y|,
\end{equation}
and $u(x_1,\ldots,x_{d+1})=e_\lambda(x_{d+1})+\xi(x_1,\ldots,x_{d+1})$ (with $l_\lambda>L$), then it holds 
\begin{multline}\label{pohoz2}
\int_{B_d(0,R)\times [-L,L]}\Big[\frac{2-d}{2}|\xi_r|^2-d\big(\frac{1}{2}|\xi_{x_{d+1}}|^2+f(x_{d+1},\xi)\big)\Big]\\
=R\int_{\partial B_d(0,R)\times [-L,L]}\Big[\frac{1}{2}|\xi_r|^2-\big(\frac{1}{2}|\xi_{x_{d+1}}|^2+f(x_{d+1},\xi)\big) \Big] 
+\int_{B_d(0,R)\times \{L\}}r \xi_r \xi_{x_{d+1}}  -\int_{B_d(0,R)\times \{-L\}}r \xi_r \xi_{x_{d+1}},
\end{multline}
where $f$ is defined in \eqref{deff}.
\end{proposition}
\begin{proof}
 We consider the stress-energy tensor (cf. \cite[Chapter 3]{book}) associated to the solution $u$ of \eqref{pde}:
\begin{equation}\label{tensor}
  T_{i, j}=u_{x_i}u_{x_j}-\delta_{ij}\Big(\frac{1}{2}|\nabla u|^2+W( u)\Big), \ 1\leq i,j\leq d+1,
\end{equation}
as well as the vector field $A=(A_1,\ldots,A_{d+1})$ in $\overline{B_d(0,R)}\times [-L,L]$, whose components are
\begin{equation}\label{compo}
A_{ j}=\sum_{i=1}^d x_i u_{x_i} u_{x_j}-x_j\big(\frac{1}{2}|\nabla u|^2+W( u)\big), \text{ for }j= 1,\ldots,d,  \text{ and } A_{d+1}=\sum_{i=1}^d x_i u_{x_i} u_{x_{d+1}}. 
\end{equation}
One can check that $\mathrm{div} A=\frac{2-d}{2}|\nabla_y u|^2-\frac{d}{2}|u_{x_{d+1}}|^2-dW(u)$, while we have $A_{d+1}=(\nabla_y u\cdot y)u_{x_{d+1}}$, and $A\cdot \frac{y}{|y|}=|y|\big(\frac{1}{2}|u_r|^2-\frac{1}{2}|u_{x_{d+1}}|^2-W(u)\big) $. Thus, \eqref{pohoz} follows from an application of the divergence theorem to $A$ in the cylinder $B_d(0,R)\times [-L,L]$.

Next, we set $e(x_1,\ldots,x_{d+1}):=e_\lambda(x_{d+1})$, and compute each integral appearing in \eqref{pohoz}, for a solution $u=\xi+e$, such that $\xi$ is cylindrically symmetric. Setting $I_0:=d\int_{B_d(0,R)\times [-L,L]}\big[W(e)+\frac{1}{2}|e_{x_{d+1}}|^2\big]$, and using the fact that $e''_\lambda=W'(e_\lambda)$, we get after an integration by parts
\begin{align*}
I_1:&=\int_{B_d(0,R)\times [-L,L]}\Big[\frac{2-d}{2}|\nabla_y u|^2-\frac{d}{2}|u_{x_{d+1}}|^2-dW(u)\Big]\\
&=\int_{B_d(0,R)\times [-L,L]}\Big[\frac{2-d}{2}|\xi_r|^2-d\big(\frac{1}{2}|\xi_{x_{d+1}}|^2+W(e+\xi)-W(e)+e_{x_{d+1}}\xi_{x_{d+1}}\big)\Big]-I_0  \\
&=\int_{B_d(0,R)\times [-L,L]}\Big[\frac{2-d}{2}|\xi_r|^2-d\big(\frac{1}{2}|\xi_{x_{d+1}}|^2+f(x_{d+1},\xi)\big)\Big]\\
& \  \  \  \ \  \  \                              -d\int_{ B_d(0,R)\times \{L\}} e_{x_{d+1}}\xi +d\int_{ B_d(0,R)\times \{-L\}} e_{x_{d+1}}\xi-I_0.
\end{align*}
Similarly, setting $\tilde I_0:=R\int_{\partial B_d(0,R)\times [-L,L]}\big[W(e)+\frac{1}{2}|e_{x_{d+1}}|^2\big]$, we obtain
\begin{align*}
I_2:&=R\int_{\partial B_d(0,R)\times [-L,L]}\Big[\frac{1}{2}|u_r|^2-\frac{1}{2}|u_{x_{d+1}}|^2-W(u) \Big] \\
&=R\int_{\partial B_d(0,R)\times [-L,L]}\Big[\frac{1}{2}|\xi_r|^2-\big(\frac{1}{2}|\xi_{x_{d+1}}|^2+W(e+\xi)-W(e)+e_{x_{d+1}}\xi_{x_{d+1}} \big)\Big] -\tilde I_0  \\
&=R\int_{\partial B_d(0,R)\times [-L,L]}\Big[\frac{1}{2}|\xi_r|^2-\big(\frac{1}{2}|\xi_{x_{d+1}}|^2+f(x_{d+1},\xi)\big)\Big]\\
& \  \  \  \ \  \  \                              -R\int_{ \partial B_d(0,R)\times \{L\}} e_{x_{d+1}}\xi +R\int_{ \partial B_d(0,R)\times \{-L\}} e_{x_{d+1}}\xi-\tilde I_0.
\end{align*}
Finally, it is clear that
\begin{align*}
I_3:&=\int_{B_d(0,R)\times \{L\}}r u_r u_{x_{d+1}}  -\int_{B_d(0,R)\times \{-L\}}r u_r u_{x_{d+1}} \\
&=\int_{B_d(0,R)\times \{L\}}r \xi_r \xi_{x_{d+1}}  -\int_{B_d(0,R)\times \{-L\}}r \xi_r \xi_{x_{d+1}}+\int_{B_d(0,R)\times \{L\}}r \xi_r e_{x_{d+1}}  -\int_{B_d(0,R)\times \{-L\}}r \xi_r e_{x_{d+1}}, 
\end{align*}
and denoting by $\sigma_d$ the area of the unit sphere of $\R^d$, we get after an integration by parts
\begin{align*}
\int_{B_d(0,R)\times \{L\}}r \xi_r e_{x_{d+1}}&=e'_\lambda(L)\sigma_d\int_0^R r^d\xi_r(r,L)dr\\  
&=e'_\lambda(L)\sigma_d\big(R^d\xi(R,L)-d\int_0^R r^{d-1}\xi(r,L)dr\big)\\
&=R\int_{ \partial B_d(0,R)\times \{L\}} e_{x_{d+1}}\xi-d\int_{ B_d(0,R)\times \{L\}} e_{x_{d+1}}\xi.
\end{align*}
Similarly, it holds
$$\int_{B_d(0,R)\times \{-L\}}r \xi_r e_{x_{d+1}}=R\int_{ \partial B_d(0,R)\times \{-L\}} e_{x_{d+1}}\xi-d\int_{ B_d(0,R)\times \{-L\}} e_{x_{d+1}}\xi.$$
By gathering the previous results and noticing that $I_0=\tilde I_0=\sigma_d R^d\int_{-L}^L\big[W(e_\lambda)+\frac{1}{2}|e'_\lambda|^2\big]$, we deduce \eqref{pohoz2}. 
\end{proof}

\end{document}